\documentclass[11pt,reqno]{amsart}
\usepackage{amsmath,amssymb,amsthm,mathrsfs,bm,scalerel,mathabx}
\usepackage{mathtools}
\usepackage{xcolor}

\usepackage{enumitem}
\usepackage{colortbl}
\usepackage[dvipsnames]{xcolor}
\usepackage[colorlinks=true,linkcolor=MidnightBlue,citecolor=MidnightBlue,urlcolor=MidnightBlue]{hyperref}

\usepackage{tikz}
\usetikzlibrary{decorations.markings,patterns,arrows.meta,calc}
\definecolor{submodblue}{RGB}{0,90,170}
\definecolor{closedblue}{RGB}{110,130,220}
\definecolor{solred}{RGB}{209,105,0}
\usepackage{caption}

\usepackage{setspace}

\theoremstyle{plain}
\newtheorem{theorem}{Theorem}[section]
\newtheorem{proposition}[theorem]{Proposition}
\newtheorem{lemma}[theorem]{Lemma}
\newtheorem{corollary}[theorem]{Corollary}

\theoremstyle{definition}

\newtheorem{remark}[theorem]{Remark}

\newcommand{\calD}{\mathcal{D}}

\newcommand{\calI}{\mathcal{I}}

\newcommand{\calL}{\mathcal{L}}

\newcommand{\calO}{\mathcal{O}}
\newcommand{\calP}{\mathcal{P}}

\newcommand{\calS}{\mathcal{S}}

\newcommand{\calV}{\mathcal{V}}

\newcommand{\mC}{\mathbb{C}}
\newcommand{\mN}{\mathbb{N}}

\newcommand{\mR}{\mathbb{R}}

\newcommand{\B}{\mathcal{U}}
\newcommand{\M}{\mathcal{M}}
\newcommand{\cl}{\operatorname{cl}}
\newcommand{\dt}{\partial_{t}}
\newcommand{\dbx}{\partial_{\bm{x}}}

\newcommand{\supp}{\operatorname{supp}}
\newcommand{\dimm}{\operatorname{dim}}
\newcommand{\ol}{\overline}
\newcommand{\mfi}{\mathfrak{i}}
\newcommand{\mfj}{\mathfrak{j}}
\newcommand{\mfm}{\mathfrak{m}}
\newcommand{\mfp}{\mathfrak{p}}
\newcommand{\mfq}{\mathfrak{q}}

\begin{document}



\title[]{Nullstellensatz for PDE systems\\with spatially tempered solutions}

\author[]{Amol Sasane}
\address{Mathematics Department, London School of Economics,
Houghton Street, London WC2A 2AE, UK}
\email{A.J.Sasane@LSE.ac.uk}

\begin{abstract}
For $d\in\mN$, let the polynomial ring  $R\!=\!\mC[T,X_{1},\cdots,X_{d}]$ be identified
with the ring of linear, constant coefficient partial differential operators in
one time variable $t$ and $d$ space variables $\bm{x}\!=\!(x_{1},\cdots,x_{d})$,
via $T\mapsto\dt$ and $X_{j}\mapsto\partial_{x_{j}}$ for
$1\!\le\! j\!\le\! d$. Set $\dbx:=(\partial_{x_{1}},\cdots,\partial_{x_{d}})$. Let
$
\textstyle
S\!=\!\calL(\calD(\mR_{t}),\calS'(\mR^{d}_{\bm{x}}))
$
be the space of distributions on $\mR^{1+d}$ that are tempered in the spatial
directions. 
A {\em solution set} in $S^{n}$ ($n\!\in\! \mN$) is 
$
\textstyle 
\B_{S}(M)\!=\!\{u\!\in\! S^{n}\!\;|\;\!r(\dt,\dbx)u\!=\!0\text{ for all }r\!\in\! M\}  
$, where $M$ is a submodule  of the $R$-module $R^{n}$ of row vectors. 
On the other hand, given $U\subset S^{n}$, the {\em equation set} of $U$ is the submodule of $R^n$ defined by 
$
\textstyle
\M(U)\!=\!\{r\!\in\! R^{n}\;|\;r(\dt,\dbx)u\!=\!0\text{ for all }u\in U\}.
$
 Then $\B_{S}\circ\M$ is the
identity map on the collection of all solution sets, but $\M\circ\B_{S}$ is not the identity map on
the set of all submodules of  $R^{n}$. A submodule $M$ of $R^{n}$ is {\em $S$-closed} if
$\M(\B_{S}(M))=M$. Then the maps $\B_{S}$ and $\M$ are mutually inverse bijections
between the $S$-closed submodules of $R^{n}$ and the solution sets in $S^{n}$.
For a submodule $M$ of $R^n$ and $r\!\in\! R^n$, let   $(M\!:\!r)$ be the ideal $\{p\!\in\! R\!\;|\;\!pr\!\in\! M\}$ of $R$. For an ideal $\mathfrak{i}$ of $R$,  $\calV(\mathfrak{i})\!=\!\{z
\!\in\! \mC^{1+d}\!\;|\;\! p(z)\!=\!0\text{ for all } p\!\in\! \mathfrak{i}\}$ is the affine
variety  of $\mathfrak{i}$. It is shown that $
\textstyle
{\scaleobj{0.98}{
\M(\B_{S}(M))\!=\!\{r\!\in \!R^{n}\!\;|\;\!\calV(M\!:\!r)\!\cap\!(\mC\!\times\!(i\mR)^{d})\!=\!\emptyset\} }}
$ for all submodules $M$ of $R^{n}$. 
Equivalently,  $\M(\B_{S}(M))$ is obtained by removing from an irredundant primary decomposition of $M$ 
those primary components whose associated primes have no zero on
 $\mC\times(i\mR)^{d}$. In particular, $M$ is $S$-closed if and only if $\calV(M\!:\!r)\cap(\mC\times(i\mR)^{d})\ne\emptyset$ for every $r\in R^{n}\setminus M$.
\end{abstract}

\vspace*{-1.25cm}
\maketitle

\vspace{-1.2cm}
{\small 
\tableofcontents}

\section{Introduction}
\label{sec:introduction}

\noindent The aim of this article is to prove a Nullstellensatz for systems of
linear, constant coefficient partial differential equations, with solutions in
the space of distributions that are tempered in the spatial directions. Given
such a system, the further equations satisfied by all of its solutions are
determined in terms of the affine varieties of the associated colon ideals.

 Let $d\in\mN\!=\!\{1,2,3,\cdots\}$. Let $\bm{x}\!=\!(x_{1},\cdots,x_{d})$ denote a (variable) vector in $\mR^d$. Partial differentiation with respect to $x_j$ is denoted by $\partial_{x_j}$. The
polynomial ring
$
R\!:=\!\mC[T,X_{1},\cdots,X_{d}]
$
is identified with the ring of constant-coefficient partial differential
operators by sending $T\mapsto\dt$ and $X_{i}\mapsto\partial_{x_{i}}$ for all
$i\in\{1,\cdots,d\}$, and $p(\dt,\dbx)$ denotes the operator corresponding to $p\in R$.

The space of distributions on $\mR^{1+d}$ is denoted by
$\calD'(\mR^{1+d})$. A (linear algebraic) subspace (not necessarily closed)
$X\subset\calD'(\mR^{1+d})$ is called a \emph{solution space} if for all
$u\in X$, we have $\dt u\in X$ and $\partial_{x_{j}}u\in X$ for all
$j\in\{1,\cdots,d\}$.

For $n\in\mN$, let $R^{n}$ denote the $R$-module of all row vectors of size $n$
with entries from $R$, and let $X^{n}$ denote the set of all column vectors
with entries from a solution space $X$. The action of a row vector 
$r\!=\!(r_{1},\cdots,r_{n})\in R^{n}$ on
a column vector $u\!=\!(u_{1},\cdots,u_{n})^{\text{t}}\in X^{n}$ is given by
$$
\textstyle
r(\dt,\dbx)u={\scaleobj{0.93}{\sum\limits_{j=1}^{n}}} \;\! r_{j}(\dt,\dbx)u_{j} \in X.
$$
Given a submodule $M$ of $R^{n}$, its {\em solution set} ({\em in} $X$) is
$$
\textstyle
\B_{X}(M)=\{u\in X^{n}\;|\;r(\dt,\dbx)u=0\ \text{ for all }r\in M\}.
$$
On the other hand, for $U\subset X^{n}$, its {\em equation set} is  
$$
\textstyle
\M(U)=\{r\in R^{n}\;|\;r(\dt,\dbx)u=0\ \text{ for all }u\in U\}.
$$
Then $\M(U)$ is a submodule of $R^{n}$. 
As $R$ is Noetherian\footnote{By the Hilbert basis theorem, see, e.g., \cite[Theorem~7.5]{AM}.}, any submodule $M$ of $R^n$ is
generated by finitely many row vectors $r_1,\cdots,r_m$ for some $m\in \mN$. If $P$
denotes the $m\times n$ matrix with these rows, then
$$
\textstyle
\B_{X}(M)=\{u\in X^{n}\;|\;P(\dt,\dbx)u=\bm{0}\},
$$
where 
$$
\textstyle 
P(\dt,\dbx)u\!=\!
\bigg[\begin{smallmatrix} r_1(\dt,\dbx)u\\[-0.1cm] {\scaleobj{0.69}{\vdots}} \\r_m(\dt,\dbx)u\end{smallmatrix}\bigg] \;\text{ and }\;
\bm{0}\!=\!\bigg[\begin{smallmatrix} 0 \\[-0.1cm] {\scaleobj{0.69}{\vdots}} \\ 0\end{smallmatrix}\bigg]\in X^m.
$$
Thus any set $\B_{X}(M)$ is  the solution set in $X^{n}$ of a {\em finite}
system of  linear constant-coefficient partial differential equations in $n$ scalar
unknowns.

In Lemma~\ref{lem:galois}, we shall show that 
$$
\textstyle
\begin{array}{rcll}
M\!\!\!\!&\subset&\!\!\!\!\M(\B_{X}(M))&\!\!\!\text{for all submodules }M
\text{ of }R^{n},\text{ and}\\[0.1cm]
U\!\!\!\!&=&\!\!\!\!\B_{X}(\M(U))&\!\!\!\text{for all solution sets }U.
\end{array}
$$
The first inclusion is strict in general. For a submodule $M$ of $R^{n}$,
we call the submodule 
 $
\textstyle \cl_{X}(M):=\M(\B_{X}(M))
$ 
of $R^n$ the  \emph{$X$-closure} of $M$. Also, $M$ is {\em $X$-closed} if $M=\cl_{X}(M)$. 
Characterising the $X$-closure is the
 `Nullstellensatz problem for systems of PDEs'. Indeed, it is the analogue of passing
from an ideal $\mathfrak{i}$  of a polynomial ring $\mC[Z_1,\cdots, Z_n]$ to the ideal $\mathcal{I}(\mathcal{V}(\mathfrak{i}))$ of the variety $\mathcal{V}(\mathfrak{i}) \subset \mC^n$ defined by $\mathfrak{i}$. 
The answer to the Nullstellensatz problem for systems of PDEs depends on the solution space:
\begin{itemize}
    \item[${\scaleobj{0.81}{\bullet}}$] For $X\!=\!C^{\infty}(\mR^{1+d})$ or $X\!=\!\calD'(\mR^{1+d})$, 
    every
submodule of $R^{n}$ is $X$-closed\footnote{This is a consequence of the fact that $C^{\infty}(\mR^{1+d})$ and $\calD'(\mR^{1+d})$ 
are injective cogenerators. The injectivity is a classical result (see, e.g., \cite{Mal}, \cite{Ehr}, \cite{Pal}). The cogenerator property follows from 
injectivity, as shown in \cite[Corollary~2.1]{Sha}.}, that is, $M\!=\!\cl_{X}(M)$ for all submodules $M$ 
of  $R^{n}$.
\item[${\scaleobj{0.81}{\bullet}}$] For $X\!=\!\calS'(\mR^{1+d})$, the space of tempered distributions on
$\mR^{1+d}$,  the $X$-closure was determined in
\cite{Shankar99}: it is obtained by removing, from an irredundant primary decomposition of $M$,
those primary components whose associated primes have no zero on
$(i\mR)^{1+d}$. 
\end{itemize}
In this article, we determine the $S$-closure, where $S$ is the space of distributions on $\mR^{1+d}$ that are tempered in the spatial directions.
We give an analogous characterisation to the one given in \cite{Shankar99}. However, the proof does not follow the steps of \cite{Shankar99}. As elements
of $S$ have no growth restriction in time, only the spatial Fourier transform
is available. The spatial Fourier transformed equations
$p(\dt,i\bm{\xi})\widehat{u}=0$ are then ordinary differential equations in
$t$ whose dependence on $\bm{\xi}$ is only distributional, and one cannot
argue frequency-wise. Instead, we use an inductive argument over semialgebraic sets of frequencies (§\ref{sec:vanish}).  Moreover, we do not use injectivity of $S$.

\goodbreak 

\subsection*{Distributions that are tempered in the spatial
directions}\label{ss:space}$\;$

\noindent 
In this article, we consider the solution space
$$
\textstyle
S:=\calL(\calD(\mR_{t}),\calS'(\mR^{d}_{\bm{x}})),
$$
the space of continuous linear maps from the space $\calD(\mR_t)$ of all test
functions of the time variable $t$ to the space $\calS'(\mR_{\bm{x}}^d)$ of all
tempered distributions of the $d$ space variables $\bm{x}$. An element of $S$ is a
distribution on $\mR^{1+d}$ that is tempered in the spatial directions alone,
with no growth restriction in the time direction. The precise definition is given in
\S\ref{sec:S}. The motivation behind considering this solution space is
given below.

If $u(t,\cdot)$ is a temperature profile, a mass density, or an energy density
on $\mR^{d}$, then it is an $\text{L}^{\infty}(\mR^d)$ function, an
$\text{L}^{1}(\mR^d)$ function, or an $\text{L}^{2}(\mR^d)$ function,
respectively. In each case, the spatial profile defines a tempered distribution. Exponential growth in the spatial direction is not  expected physically, and is  excluded when we insist that the spatial profile is in $\calS'(\mR_{\bm{x}}^d)$. We do not impose any growth restriction 
 in the time direction, since exponentials do appear as physical solutions
  already in the case of ordinary differential equations. 
 
Tempered behaviour in the spatial directions is a natural condition also because $\calD'(\mR^{1+d})$ is  `too large', and admits `noncausal' solutions, for instance  in  the heat equation, as recalled below (A.N. Tychonoff's example; see, e.g., \cite[Ch.~4, Example~2, p.50]{Hellwig} or \cite{Tyc}). Define $f\in C^\infty( \mR)$  by
$$
\textstyle
f(t)=\left\{\!\!\begin{array}{ll}
             e^{-\frac{1}{t^2}} &\!\! \textrm{if } \;t\!>\! 0,\\
             0 &\!\!\textrm{if }\; t\!\le\! 0.
            \end{array} \right.
$$
 It can be shown that 
$$
\textstyle
u(t,x)={\scaleobj{0.93}{\sum\limits_{m=0}^{\infty}}}\;\! f^{(m)}(t)\frac{x^{2m}}{(2m)!}
$$
converges uniformly on compact subsets of $\mR^{2}$. Moreover $u$ solves the heat equation $\dt u\!=\!\partial_{x}^{2}u$. So
the solution set of the heat equation in $\calD'(\mR^{2})$ contains a solution
that vanishes identically in the past, and is nonzero in the future. This is not expected physically. 
It can be shown that  
there are no $T,A,M>0$ such that $|u(t,x)|\le Me^{Ax^{2}}$ for all $(t,x)\in [0,T]\times\mR$ (see, e.g., \cite[Ch.~4, Theorem, p.44]{Hellwig}), 
and $u\not\in S$ (see, e.g., \cite{Sasane2004}).

Elements $u$ of $S$ may be Fourier transformed in the spatial variables alone. A
single partial differential equation 
$$
\textstyle p(\dt,\dbx)u\!=\!0
$$ 
then formally becomes a family of ordinary differential
equations 
$$
\textstyle
p(\dt,i\xi_{1},\cdots,i\xi_{d})\widehat{u}=0, \quad 
\bm{\xi}\!=\!(\xi_{1},\cdots,\xi_{d})\in\mR^{d}.
$$
 This tool is used to prove our algebraic characterisation of the $S$-closure of modules, since it converts the analytic operation of differentiation with respect to $x_j$ into the algebraic operation of multiplication by $i\xi_j$.

\subsection*{Main results}\label{ss:main}$\;$

\noindent
Throughout $n,d\in \mN$. For a submodule $M$ of $R^{n}$ and $r\in R^{n}$, define the ideal $(M\!:\!r)$ of $R$ by  
$$
\textstyle (M\!:\!r)=\{p\in R\;|\;pr\in M\}.
$$
For an ideal $\mathfrak{i}$ of $R$,  the {\em affine
variety  of $\mathfrak{i}$} is 
$$
\textstyle \calV(\mathfrak{i})\!=\!\{z
\!\in\! \mC^{1+d}\;|\; p(z)\!=\!0\text{ for all } p\in \mathfrak{i}\}.
$$
Let $\Lambda:=\mC\times(i\mR)^{d}$.  
Our main result (proved in \S\ref{sec:null}) is: 

\begin{theorem}[Nullstellensatz]
\label{thm:A}$\;$ 

\noindent  If $M$ is a submodule of $R^{n},$ then
$
\cl_{S}(M)\!=\!\{r\!\in\! R^{n}\;|\;\calV(M\!:\!r)\cap \Lambda\!=\!\emptyset\}.
$ 
\end{theorem}

\begin{figure}[h]
\centering
\begin{tikzpicture}[scale=0.87,
  >={To[length=1.2mm]},
  midarrow/.style={postaction={decorate},
    decoration={markings,mark=at position 0.55 with {\arrow{>}}}}
]
  \draw[submodblue, thick] (0,0) circle (2.1);
  \node[submodblue] at (0,2.45) {\small Submodules of $R^{n}$};
  \fill[closedblue!20] (0,0) circle (1.3);
  \draw[closedblue, thick] (0,0) circle (1.3);
  \node[closedblue!70!black] at (0,-0.81) {\small $S$-closed};
  \draw[solred, thick] (7,0) circle (2.1);
  \node[solred] at (6.9,2.45) {\small Solution sets in $S^{n}$};
  \coordinate (M) at (0,1.72);
  \coordinate (C) at (0,0);
  \coordinate (B) at (7,0);
  \fill[submodblue] (M) circle (1.8pt);
  \node[submodblue, left] at (M) {${\scriptstyle M}$};
  \fill[closedblue] (C) circle (1.8pt);
  \node[closedblue!70!black, left] at (C) {${\scriptstyle \cl_{S}(M)}$};
  \fill[solred] (B) circle (1.8pt);
  \node[solred, right] at (B) {${\scriptstyle \B_{S}(M)}$};
  \draw[closedblue, thick, dashed, ->] (M) -- ($(C)+(0,0.1)$);
  \draw[solred, thick, midarrow] (M) -- (B);
  \draw[closedblue, thick, midarrow] (B) -- (C);
  \draw[solred, ->, thick] (2.9,1.6) -- (3.9,1.6);
  \node[solred, above] at (3.4,1.6) {$\B_{S}$};
  \draw[closedblue, ->, thick] (3.9,-0.5) -- (2.9,-0.5);
  \node[closedblue, below] at (3.4,-0.5) {$\M$};
\end{tikzpicture}
\caption*{\small The maps $\B_{S}$ and $\M$. Every submodule $M$ has the same solution
set as its $S$-closure $\cl_{S}(M)=\M(\B_{S}(M))$. The maps $\B_{S}$ and $\M$ are
mutually inverse, inclusion-reversing bijections between the $S$-closed
submodules (shaded) and the solution sets. Theorem~\ref{thm:A} describes
$\cl_{S}(M)$ algebraic-geometrically.}
\label{fig:galois}
\end{figure}

\begin{corollary}\label{cor:closedintro} $\;$

\noindent 
A submodule $M$ of $R^{n}$ is $S$-closed if and only if
$$
\textstyle 
\text{\em for all }r\!\in\! R^{n}\setminus M,\;\textstyle \calV(M\!:\!r)\cap \Lambda \ne\emptyset.
$$
\noindent 
Moreover$,$ $\B_{S}$ and $\M$ are mutually inverse$,$ inclusion-reversing
bijections between the set of all $S$-closed submodules of $R^{n}$ and the
collection  of all solution sets in $S^{n}$.
\end{corollary}

\noindent 
Theorem~\ref{thm:A} can also be expressed in terms of a primary decomposition of $M$ (see Theorem~\ref{thm:primary} in \S\ref{sec:primary}). If 
$M\!=\!Q_{1}\cap\cdots\cap Q_{\nu}$ 
is an irredundant intersection of primary submodules, with $Q_{i}$ being $\mfp_{i}$-primary,  then the $S$-closure
of $M$ is the intersection of those $Q_{i}$ for which
$\calV(\mfp_{i})\cap\Lambda\ne\emptyset$. Thus $M$ is $S$-closed if and only if each $\mfp_{i}$ has this property.

\subsection*{Outline of the proof}\label{ss:outline}$\;$ 

\noindent 
The inclusion $\{r\!\in\! R^{n}\;|\;\calV(M\!:\!r)\cap\Lambda \!=\!\emptyset\}\subset \cl_{S}(M)$ in Theorem~\ref{thm:A} reduces to a statement about a
\emph{scalar} unknown. Indeed, let $u\in\B_{S}(M)$, and let $r\in R^{n}$ satisfy
$\calV(M\!:\!r)\cap\Lambda=\emptyset$. Put $\widetilde{u}:=r(\dt,\dbx)u \in S$. 
For every $p\in(M\!:\!r)$, we have $pr\in M$, and so 
 $
\textstyle p(\dt,\dbx)\widetilde{u}=(pr)(\dt,\dbx)u=0.
$ 
Thus the scalar distribution $\widetilde{u}$ is annihilated by every element of the ideal
$(M\!:\!r)$. Using the condition that $\calV(M\!:\!r)\cap\Lambda=\emptyset$, 
we show in Theorem~\ref{thm:vanish} that $\widetilde{u}=0$.  As
$u\in\B_{S}(M)$ was arbitrary, $r\in\cl_{S}(M)$.
Hence $r\in \cl_{S}(M)$. 

The reverse inclusion $\cl_{S}(M)\subset \{r\!\in\! R^{n}\;|\;\calV(M\!:\!r)\cap\Lambda \!=\!\emptyset\}$
is proved in \S\ref{sec:construct}. 
For $r\in R^{n}$ with $\calV(M\!:\!r)\cap\Lambda\neq\emptyset$, we construct
(in Theorem~\ref{thm:construct}) a solution $u\in\B_{S}(M)$ such that
$r(\dt,\dbx)u\neq0$, and so $r\notin\cl_{S}(M)$. The entries of $u$ are
polynomial multiples of $e^{\sigma t+\bm{\lambda}\cdot\bm{x}}$, where
$(\sigma,\bm{\lambda})\in\calV(M\!:\!r)\cap\Lambda$.

Combining these two inclusions, Theorem~\ref{thm:A} follows from
Theorem~\ref{thm:vanish} and Theorem~\ref{thm:construct} (see
\S\ref{sec:null}).

\subsection*{Comparison with earlier work}\label{ss:earlier}$\;$

\noindent 
The space $S=\calL(\calD(\mR_{t}),\calS'(\mR^{d}_{\bm{x}}))$ was introduced in \cite{Sasane2003,Sasane2004}, in
connection with the control theoretic properties of autonomy and
controllability associated with systems described by linear constant coefficient partial differential equations. 
The space was also the solution space considered in
\cite{SasaneIsrael,SasaneWagner,MSS}.

In \cite{Sasane2003} the $S$-closure was determined for $d=1$, assuming that
the solution set is \emph{time-controllable} (that is, that any two solutions
can be concatenated, after a delay, within the solution set). That assumption
was an artefact of the method. For $p\in\mC[T,X]$, let $c_p\in\mC[X]$ be a
greatest common divisor of the coefficients of $p$ regarded as a polynomial
in $T$. If $u\in S$ satisfies
$p(\dt,\partial_{x})u=0$ and $u|_{t<0}=0$, then
$\supp\widehat{u}(\varphi)\subset\{\xi\in\mR\mid c_p(i\xi)=0\}$ for every
$\varphi\in\calD(\mR_{t})$ (see \cite[Lemma~5.1]{Sasane2003}). No such relation was available for solutions with
nonvanishing past, and time-controllability was used to reduce to that case:
concatenating the zero solution with a solution that violates a given
equation yields one with vanishing past that still violates it.
Theorem~\ref{thm:A} holds without the time-controllability assumption, and for all $d\in\mN$.

In \cite{SasaneIsrael}, for a polynomial $p\in R$, an algebraic-geometric
characterisation of the triviality of the space of \emph{null solutions in
$S$} (that is, $u\in S$ satisfying $p(\dt,\dbx)u=0$ and $u|_{t<0}=0$) was
given. The proof in \S\ref{sec:vanish} shares some ingredients with
\cite{SasaneIsrael}, namely the spatial Fourier transform and Schwartz's
structure theorem for distributions supported on a submanifold. Instead of Holmgren's uniqueness theorem
and real-analytic parametrisations of zero sets, we use an algebraic lemma
(Lemma~\ref{lem:generic}). 
Given an ideal $\mfi$ of $R$ and an irreducible affine variety
$Y\subset\mC^{d}$ containing a Zariski dense set $iZ$ of purely imaginary
points, with $\calV(\mfi)\cap(\mC\times iZ)=\emptyset$, Lemma~\ref{lem:generic} produces an
element $c+\sum_{k}h_{k}b_{k}$ in $\mfi$, where $c$ is a
polynomial in the spatial variables alone that does not vanish identically
on $Y$, and the $b_{k}$ vanish on $Y$.
 This is combined with the dimension
theory of semialgebraic sets to obtain Theorem~\ref{thm:vanish}.

\subsection*{Organisation}\label{ss:prereq}
The article is organised as follows.

\begin{center}
\renewcommand{\arraystretch}{1.2}
\resizebox{0.999\textwidth}{!}{
\begin{tabular}{|c|p{0.87\textwidth}|}
\hline
\rowcolor{gray!20}
\textbf{Section} & \textbf{Content}\\
\hline
\S\ref{sec:notation} & Background: notation and preliminary results.\\
\hline
\S\ref{sec:vanish} & Proof of the vanishing theorem (Theorem~\ref{thm:vanish}).\\
\hline
\S\ref{sec:construct} & Construction of polynomial-exponential solutions (Theorem~\ref{thm:construct}).\\
\hline
\S\ref{sec:null} & Proof of the Nullstellensatz (Theorem~\ref{thm:A}) and Corollary~\ref{cor:closedintro}.\\
\hline
\S\ref{sec:primary} & Primary decomposition form of the Nullstellensatz (Theorem~\ref{thm:primary}).\\
\hline
\end{tabular}
}
\end{center}

\section{Background}\label{sec:notation}

\noindent For a subset $J\subset \mC[Z_1,\cdots, Z_{N}]$, we define
$$
\textstyle
\calV(J)=\{\bm{\zeta}\in \mC^{N}\;|\;p(\bm{\zeta})=0
\text{ for all }p\in J\}.
$$
For a subset $E\subset\mC^{N}$, we define the ideal $\calI(E)$ of
$\mC[Z_1,\cdots, Z_{N}]$ by
$$
\textstyle
\calI(E)=\{p\in \mC[Z_1,\cdots, Z_{N}]\;|\;p(\bm{\zeta})=0\text{ for all }\bm{\zeta}\in E\}.
$$
We use this notation for $R$ (where $(Z_{1},\cdots,Z_{N})=(T,X_{1},\cdots,X_{d})$), as well as for
$\mC[X_{1},\cdots,X_{d}]$ (where $(Z_{1},\cdots,Z_{N})=(X_{1},\cdots,X_{d})$).  
If $k\in \mN$ and $p_{1},\cdots,p_{k}\in R$, then  $\langle p_{1},\cdots,p_{k}\rangle$ denotes the ideal of $R$ they generate. 
For $(\sigma,\bm{\lambda})\in\mC^{1+d}$,
 $$
\textstyle
\mfm_{(\sigma,\bm{\lambda})}:=\langle T-\sigma, X_{1}-\lambda_{1},\cdots,
X_{d}-\lambda_{d}\rangle
$$ 
is the maximal ideal of all polynomials in $R$ vanishing at
$(\sigma,\bm{\lambda})$, that is,
$\mfm_{(\sigma,\bm{\lambda})}=\calI(\{(\sigma,\bm{\lambda})\})$.

\goodbreak 

\noindent 
If $\mfi$ is an ideal of $\mC[Z_{1},\cdots,Z_{N}]$, then its {\em radical} is the ideal defined by $\sqrt{\mfi}:=\{p\in \mC[Z_{1},\cdots,Z_{N}]\;|\;p^{m}\in\mfi\text{ for some }m\in\mN\}$. 
We will also use the following facts about ideals
$\mfi,\mfi_{1},\cdots,\mfi_{m}$ of $\mC[Z_{1},\cdots,Z_{N}]$:
\begin{itemize}
\item[${\scaleobj{0.81}{\bullet}}$] $\sqrt{\mfi_{1}\cap\cdots\cap \mfi_{m}}=\sqrt{\mfi_{1}}\cap\cdots\cap \sqrt{\mfi_{m}}$ (\cite[Ch.~4, \S3, Prop.~16]{CLO}).
\item[${\scaleobj{0.81}{\bullet}}$] $\calV(\sqrt{\mfi})=\calV(\mfi)$ (if $p^{k}\in\mfi$, then $p$ vanishes wherever $p^{k}$ does).
\item[${\scaleobj{0.81}{\bullet}}$] $\calV(\mfi_{1}\cap\cdots\cap \mfi_{m})=\calV(\mfi_{1})\cup\cdots\cup\calV(\mfi_{m})$ 
(see, e.g., \cite[Ch.~4, \S3, Thm.~15]{CLO}).
\end{itemize}
For $N\!\in\! \mN$ and a multi-index $\bm{\alpha}\!=\! (\alpha_1,\cdots, \alpha_N)\!\in \!(\mN\cup\{0\})^N$, the {\em order} of $\bm{\alpha}$ is 
 $
\textstyle
|\bm{\alpha}|:=\alpha_{1}+\cdots+\alpha_{N}$, and we set $
\bm{\alpha}!:=\alpha_{1}!\cdots\alpha_{N}!$. Also, for 
$\bm{x}=(x_{1},\cdots,x_{N})$, 
 $
\textstyle
{\bm{x}}^{\bm{\alpha}}:=x_{1}^{\alpha_{1}}\cdots x_{N}^{\alpha_{N}}.
$ 
Similarly,   $
\partial_{\bm{x}}^{\bm{\alpha}}:=\partial_{x_{1}}^{\alpha_{1}}\cdots
\partial_{x_{N}}^{\alpha_{N}}.
$ 
For $j\in\{1,\cdots,N\}$, $\bm{e}_{j}$ denotes the multi-index with $1$ in the
$j^{\text{th}}$ place and $0$ elsewhere. We set $\bm{\lambda}\cdot\bm{x}:=\lambda_{1}x_{1}+\cdots+\lambda_{d}x_{d}$ for 
 $\bm{\lambda}\!=\!(\lambda_1,\cdots, \lambda_d)\in\mC^{d}$ and $\bm{x}\!=\!(x_1,\cdots, x_d)\in\mR^{d}$. 
 The Euclidean norm of $\bm{x}\in\mR^{d}$ is given by $\|\bm{x}\|:=\sqrt{\bm{x}\cdot\bm{x}}$.

\subsection*{Solution sets and the Galois connection}\label{ss:galois} 
For a solution space $X$, $(\B_{X},\M)$ is an (order-reversing) Galois connection between the
submodules of $R^{n}$ and the collection of solution sets in  $X^{n}$, both ordered by inclusion. 
For the general notion of a Galois connection, see, e.g., \cite[\S3.3]{Ago}. 
 As noted in the introduction, each $\B_{X}(M)$ is the solution set of a finite system of PDEs.

\begin{lemma}\label{lem:galois}
Let $X$ be a solution space$,$ $M,M_{1},M_{2}$ submodules of $R^{n},$ and $U,U_{1},U_{2}\subset X^{n}$. 
Then we have$\;\!:$
\begin{itemize}
\item[{\em (1)}] If $M_{1}\subset M_{2},$ then $\B_{X}(M_{2})\subset\B_{X}(M_{1})$.
\item[{\em (2)}] If $U_{1}\subset U_{2},$ then $\M(U_{2})\subset\M(U_{1})$.
\item[{\em (3)}] $M\subset\cl_{X}(M)$.
\item[{\em (4)}] $U\subset\B_{X}(\M(U))$.
\item[{\em (5)}] $\B_{X}(\cl_{X}(M))=\B_{X}(M)$.
\item[{\em (6)}] $\M(\B_{X}(\M(U)))=\M(U)$.
\item[{\em (7)}] If $U$ is a solution set$,$ then $\B_{X}(\M(U))=U$.
\item[{\em (8)}] $\cl_{X}(\cl_{X}(M))=\cl_{X}(M)$.
\item[{\em (9)}] $\B_{X}(M_{1})=\B_{X}(M_{2})$ if and only if
$\cl_{X}(M_{1})=\cl_{X}(M_{2})$.
\end{itemize}
\end{lemma}

\begin{proof}
(1) and (2) follow immediately from the definitions.

\noindent (3) Every $r\in M$ annihilates each $u\in\B_{X}(M)$, so
$r\in\M(\B_{X}(M))=\cl_{X}(M)$.

\noindent (4) Every $u\in U$ is annihilated by every $r\in\M(U)$, so
$u\in\B_{X}(\M(U))$.

\noindent (5) Using (1) in (3) gives
$\B_{X}(\cl_{X}(M))\subset\B_{X}(M)$. Also, (4) with $U=\B_{X}(M)$ 

\noindent \phantom{(5) }gives
$\B_{X}(M)\subset\B_{X}(\M(\B_{X}(M)))=\B_{X}(\cl_{X}(M))$.

\noindent  (6) Using (2) in (4) gives
$\M(\B_{X}(\M(U)))\subset\M(U)$. Also, (3) applied to the 

\noindent \phantom{(6) }submodule $\M(U)$ gives $\M(U)\subset\M(\B_{X}(\M(U)))$.

\noindent 
(7) If $U=\B_{X}(M)$, then (5) gives
$\B_{X}(\M(U))\!=\!\B_{X}(\cl_{X}(M))\!=\!\B_{X}(M)\!=\!U$.

\noindent (8) Using (5), 
$\cl_{X}(\cl_{X}(M))\!=\!\M(\B_{X}(\cl_{X}(M)))\!=\!\M(\B_{X}(M))\!=\!\cl_{X}(M)$.

\noindent 
(9) If $\B_{X}(M_{1})=\B_{X}(M_{2})$, then applying $\M$ gives
$\cl_{X}(M_{1})=\cl_{X}(M_{2})$. 

\noindent \phantom{(9) }Conversely, if the closures match, i.e., $\cl_{X}(M_{1})=\cl_{X}(M_{2})$, then
by (5), \noindent \phantom{(9) }we obtain 
$\B_{X}(M_{1})=\B_{X}(\cl_{X}(M_{1}))=\B_{X}(\cl_{X}(M_{2}))=\B_{X}(M_{2})$.
\end{proof}

\noindent 
Thus, $\B_{X}$ and $\M$ are mutually inverse bijections between the solution sets 
in $X^{n}$ and the $X$-closed submodules of $R^{n}$.

\noindent Recall that for a submodule $M$ of $R^{n}$ and  $r\in R^{n}$,  $(M\!:\!r)=\{p\in R\;|\;pr\in M\}$
is an ideal of $R$. We have $r\in M$ if and only if $1\in(M\!:\!r)$. \label{912261443}

\begin{lemma}\label{lem:colon}
Let $M$ be a submodule of $R^{n},$ $r\in R^{n},$ and 
$(\sigma,\bm{\lambda})\!\in\!\mC^{1+d}$. Then$\;\!:$
\begin{itemize}
    \item[{\em (1)}] $(\sigma,\bm{\lambda})\in\calV(M\!:\!r)$ if and only if $
(M\!:\!r)\subset\mfm_{(\sigma,\bm{\lambda})}$.
\item[{\em (2)}] $r\in M$ if and only if  $\calV(M\!:\!r)=\emptyset$.
\end{itemize} 
\end{lemma}
\begin{proof}(1) If $(\sigma,\bm{\lambda})\in\calV(M\!:\!r)$, then for all $p\in (M\!:\!r)$, $p(\sigma,\bm{\lambda})=0$, and so $p\in \mfm_{(\sigma,\bm{\lambda})}$, giving $(M\!:\!r)\subset\mfm_{(\sigma,\bm{\lambda})}$. Conversely, if $(M\!:\!r)\subset\mfm_{(\sigma,\bm{\lambda})}$, then for all $p\in (M\!:\!r)$, $p(\sigma,\bm{\lambda})=0$, and so $(\sigma,\bm{\lambda})\in\calV(M\!:\!r)$. 

\noindent (2) If $r\in M$, then $1\in(M\!:\!r)$, and so $\calV(M\!:\!r)=\emptyset$. Conversely, 
if $r\not\in M$, then $1\notin(M\!:\!r)$, i.e., $(M\!:\!r)$ is a proper ideal of $R$.
By Hilbert's Nullstellensatz (Theorem~\ref{thm:HNS}), $\calV(M\!:\!r)\neq\emptyset$.
\end{proof}

\subsection*{Solution space $S$}\label{sec:S}
For background on distribution theory, see, e.g., \cite{HormanderI}, \cite{Schwartz},
or \cite{Treves}. 
The space of smooth
functions $\varphi:\mR\to\mC$ with compact support, with the usual inductive limit topology, is denoted by $\calD(\mR)$.  
We use $\calS(\mR^d)$ for the Schwartz space of test functions. The space of tempered 
distributions is denoted by $\calS'(\mR^d)$. The nature (`temporal' or `spatial') of the independent variable 
is sometimes indicated by using the subscripts $t,\bm{x}$.  

The {\em space of distributions on $\mR^{1+d}$ tempered in the spatial
  directions}, denoted by $\calL(\calD(\mR), \calS'(\mR^d))$, is the set of all
continuous linear transformations $u:\calD(\mR)\to \calS'(\mR^d)$, where
$\calD(\mR)$ is endowed with its inductive limit topology, and
$\calS'(\mR^d)$ is equipped with the weak dual topology
$\sigma(\calS',\calS)$.  We endow $\calL(\calD(\mR), \calS'(\mR^d))$
with the topology $\calL_\sigma(\calD(\mR),\calS'(\mR^d))$ of
pointwise convergence. For notational ease, we denote $\calL(\calD(\mR), \calS'(\mR^d))$ simply by $S$. 
The value of $u$ at $\varphi\in\calD(\mR_{t})$ is denoted by  $u(\varphi)\in
\calS'(\mR^{d})$. For $u\in S$, we define
$$
\textstyle 
\begin{array}{rcl} 
(\dt u)(\varphi)\!\!\!&:=&\!\!\!-u(\varphi')\text{ and }\\[0.06cm]
(\partial_{x_{j}}u)(\varphi)\!\!\!&:=&\!\!\!\partial_{x_{j}}(u(\varphi))
\;\;(1\!\le\! j\!\le\! d)
\end{array} \bigg\} \text{ for all }\varphi\in \calD(\mR_{t}).
$$
Then $\dt u$ and $\partial_{x_{j}}u$ ($1\!\le\! j\!\le\! d$) belong to $S$.  
By the Schwartz kernel theorem (see, e.g., \cite[Theorem~51.7]{Treves}), applied to the
separately continuous bilinear form
$(\varphi,\psi)\mapsto\langle u(\varphi),\psi\rangle$ (see the proof of
Lemma~\ref{lem:kernel}(1) for the separate continuity), each $u\in S$ determines
a unique $U\in\calD'(\mR^{1+d})$ such that 
$\langle U,\varphi\otimes\psi\rangle=\langle u(\varphi),\psi\rangle$ for
all $\varphi\in\calD(\mR_{t})$ and $\psi\in\calD(\mR^{d}_{\bm{x}})$. Moreover, 
$u\mapsto U$ is injective. 
We thus regard $S$ as a subspace of
$\calD'(\mR^{1+d})$. The derivatives above agree with the
distributional derivatives. So $S$ is a solution space.

\subsection*{Multipliers and exponentials} 
For $m\in \mN\cup\{0\}$, define the  seminorm 
$$
\textstyle
N_m(\psi):=\max\limits_{|\bm{\alpha}|\le m}\;\sup\limits_{\bm{x}\in\mR^{d}}
(1+\|\bm{x}\|)^{m} |\partial_{\bm{x}}^{\bm{\alpha}}\psi(\bm{x})|
\text{ for all }\psi\in\calS(\mR^{d}).
$$
The seminorms $N_m$ define the topology of $\calS(\mR^{d})$. Thus a linear
functional $w$ on $\calS(\mR^{d})$ belongs to $\calS'(\mR^{d})$ if and only
if there exist $C>0$ and an $m\in \mN\cup\{0\}$ such that
$|\langle w,\psi\rangle|\le CN_{m}(\psi)$ for all $\psi\in\calS(\mR^{d})$. 
For $(\sigma,\bm{\lambda})\in\mC^{1+d}$, we define 
$$
\textstyle
e_{(\sigma,\bm{\lambda})}(t,\bm{x}):=
e^{\sigma t+\bm{\lambda}\cdot\bm{x}} \text{ for all }(t,\bm{x})\in \mR^{1+d}.
$$
We have $\dt e_{(\sigma,\bm{\lambda})}=\sigma e_{(\sigma,\bm{\lambda})}$ and
$\partial_{x_{j}}e_{(\sigma,\bm{\lambda})}=\lambda_{j} e_{(\sigma,\bm{\lambda})}$
for $j\in\{1,\cdots,d\}$. So for $p\in R$, we have 
 $
\textstyle
p(\dt,\dbx)e_{(\sigma,\bm{\lambda})}=p(\sigma,\bm{\lambda})e_{(\sigma,\bm{\lambda})}.
$ 

If $u:\mR^{1+d}\to\mC$ is continuous, and $\varphi\in\calD(\mR_{t})$, then 
$$
\textstyle
u_{\varphi}(\bm{x}):=\int_{\mR}u(t,\bm{x})\varphi(t)\,dt\text{ for all }\bm{x}\in \mR^d,
$$
defines a continuous function $u_\varphi$, called the {\em $\varphi$-profile of $u$}. 
We use the same symbol to denote the distribution corresponding to $u_\varphi$, where the latter is defined via 
 $
\textstyle
\langle u_\varphi, \psi\rangle:= \int_{\mR^d} u_\varphi(\bm{x}) \psi(\bm{x})\, d\bm{x}$ for all $\psi \in \calD(\mR^d_{\bm{x}}).
$ 
If for each $\varphi\in\calD(\mR_{t})$, this distribution $u_\varphi\in \calS'(\mR^{d})$, and moreover the map $\varphi\mapsto u_\varphi$
 defines an element of $S$, then we simply say $u\in S$. 
A function $\theta:\mR^d\to \mC$ is said to {\em grow at most polynomially} if there exist a $C>0$ and a nonnegative integer $k$ such that for all $\bm{x}\in \mR^d$, we have $|\theta(\bm{x})|\le C(1+\|\bm{x}\|)^k$.

For  $\theta\in C^{\infty}(\mR^{d})$ such that $\theta$ and all its
partial derivatives grow at most polynomially, and $u\in S$, 
we define $(\theta u)(\varphi):=\theta\cdot u(\varphi)$ for all $\varphi \in \calD(\mR_{t})$. 
Then $\theta u\in S$. Also, multiplication by $\theta$ commutes with $\dt:S\to S$.

We denote by $\mC[t,\bm{x}]$ the space of polynomial functions on
$\mR^{1+d}$ in the variables $(t,\bm{x})$ with complex coefficients, and by
$\mC[\bm{x}]$ its subspace of polynomial functions of $\bm{x}$ alone. These are
to be distinguished from the ring $R=\mC[T,\bm{X}]$ of polynomials in the
indeterminates $T,X_{1},\cdots,X_{d}$, which describe the differential
operators $p(\dt,\dbx)$.

We now show that if $\bm{\alpha}\in \mR^d\setminus\{\bm{0}\}$, then nonzero polynomials times 
exponentials $e^{\bm{\alpha}\cdot \bm{x}}$ are not tempered. 

\begin{lemma}\label{lem:notempered}$\;$

\noindent 
 If 
$0\neq p\in\mC[\bm{x}],$ then for each $\bm{\alpha}\in\mR^{d}\setminus \{\bm{0}\},$ there is no 
$w\in\calS'(\mR^{d})$ such that
$$
\textstyle
\langle w,\psi\rangle=\int_{\mR^{d}}p(\bm{x})
e^{\bm{\alpha}\cdot\bm{x}}\psi(\bm{x})\,d\bm{x}\;
\text{ \em for all }\psi\in\calD(\mR^{d}).
$$
\end{lemma}

\begin{proof}
Let $m:=\deg p$ and $\bm{\alpha}\in \mR^d\setminus\{\bm{0}\}$. Let $p_m$ be the principal part of $p$, that is, the homogeneous part of $p$ of degree $m$. 
As the nonzero  polynomial $p_{m}$ cannot vanish on the nonempty open set 
 $\{\bm x\in\mathbb R^d:\bm\alpha\cdot\bm x>0\}$, there exists an $\bm{x}_*\in\mathbb R^d$ such that
$
\bm\alpha\cdot\bm x_*>0$ and $
p_{m}(\bm x_*)\ne0.
$ 
Set 
$$
\textstyle \bm v:=\frac{1}{\|\bm{x}_*\|}\bm x_*
$$
($\bm{x}_{*}\ne\bm{0}$, as $\bm{\alpha}\cdot\bm{x}_{*}>0$). Then 
$\|\bm v\|=1$, $a:=\bm\alpha\cdot\bm v>0$, and $p_{m}(\bm v)\ne0$. 

Let $\psi_*\in\calD(\mathbb R^d)$ be such that $\psi_*\ge0$, $\supp\psi_*\subset K:=\{\bm y\in\mathbb R^d:\|\bm y\|\le1\}$, and
 $
\textstyle
\int_{\mathbb R^d}\psi_*(\bm y)\,d\bm y=1.
$ 
Set 
$$
\textstyle
I:=\int_{\mathbb R^d}
e^{\bm\alpha\cdot\bm y}\psi_*(\bm y)\,d\bm y>0.
$$
For $s\ge1$, define
 $
\textstyle
\psi_{*,s}(\bm x):=\psi_*(\bm x-s\bm v) \text{ for all }\bm x \in \mR^d.
$

Since $p$ has degree $m$, and principal part $p_{m}$, we have
$$
\textstyle
\frac{1}{s^{m}}p(s\bm v+\bm y)\rightarrow p_{m}(\bm v)
\text{ uniformly on }K \text{ as }s\to+\infty.
$$
Thus 
$$
\textstyle
\lim\limits_{s\to +\infty }
\frac{1}{s^{m}}\int_{\mathbb R^d}
p(s\bm v+\bm y)e^{\bm\alpha\cdot\bm y}
\psi_*(\bm y)\,d\bm y =
p_{m}(\bm v)\int_{\mathbb R^d}
e^{\bm\alpha\cdot\bm y}\psi_*(\bm y)\,d\bm y
=p_m(\bm v)I\ne0.
$$
It follows that there exist $s_*\ge1$ and $c_0>0$ such that
$$
\textstyle
|
\int_{\mathbb R^d}
p(s\bm v+\bm y)e^{\bm\alpha\cdot\bm y}
\psi_*(\bm y)\,d\bm y|
\ge c_0 s^m
\text{ for all }s\ge s_*.
$$
Suppose that there exists a $w\in\calS'(\mathbb R^d)$ such that 
$$
\textstyle 
\langle w,\psi\rangle=\int_{\mR^{d}}p(\bm{x})
e^{\bm{\alpha}\cdot\bm{x}}\psi(\bm{x})\,d\bm{x}\;\;
\text{ for all }\psi\in\calD(\mR^{d}).
$$
Applying this to $\psi_{*,s}$, and with the change of variables $\bm x=s\bm v+\bm y$, we get
$$
\textstyle
\langle w,\psi_{*,s}\rangle
=e^{s(\bm{\alpha}\cdot \bm{v})}
\int_{\mathbb R^d}
p(s\bm v+\bm y)e^{\bm\alpha\cdot\bm y}
\psi_*(\bm y)\,d\bm y
$$
and so 
\begin{equation}
\label{eq:1412262211}
\textstyle
|\langle w,\psi_{*,s}\rangle|
\ge c_0 s^m e^{as}
\text{ for all }s\ge s_*.
\end{equation}
On the other hand, since $w$ is tempered, there exist $C>0$ and a nonnegative integer $m_*$ such that
$
\textstyle
|\langle w,\psi\rangle|\le C N_{m_*}(\psi)$  for all $\psi\in\calS(\mathbb R^d)$. 
By the definition of $N_{m_*}$, and since
$\supp\psi_{*,s}\subseteq\{\bm x\in \mR^d:\|\bm x-s\bm v\|\le1\}$, we have for all $s\ge 1$ that 
$$
\textstyle
\begin{array}{rcl}
N_{m_*}(\psi_{*,s})
\!\!\!&=&\!\!\!\max\limits_{|\bm{\beta}|\le m_*}
\sup\limits_{\bm x\in\mathbb R^d}
(1+\|\bm x\|)^{m_*}
|(\partial_{\bm{x}}^{\bm{\beta}} (\psi_*(\cdot-s\bm v)))(\bm{x})|\\
\!\!\!&\le&\!\!\! (3s)^{m_*}
\max\limits_{|\bm{\beta}|\le m_*}
\sup\limits_{\bm x\in\mathbb R^d}
|(\partial_{\bm{x}}^{\bm{\beta}}\psi_*)(\bm x)|.
\end{array}
$$
Thus there exists a constant $C_0>0$ such that 
\begin{equation}
\label{eq:1412262213}
\textstyle
|\langle w,\psi_{*,s}\rangle|\le C_0 s^{m_*}\text{ for all }s\ge 1.
\end{equation}
Combining the two estimates from \eqref{eq:1412262211} and \eqref{eq:1412262213}, we obtain
$$
\textstyle
c_0 s^m e^{as}\le C_0 s^{m_*}
\text{ for all }s\ge s_*.
$$
As $a>0$, we get the contradiction $0<c_0\le 0=C_0\lim\limits_{s\to +\infty} s^{m_*-m}e^{-as}$. 
\end{proof}

\noindent We now determine which
polynomial-exponential functions belong to $S$.

\begin{lemma}\label{lem:exp}
Let $(\sigma,\bm{\lambda})\in\mC^{1+d},$ and $q\in\mC[t,\bm{x}]\setminus \{0\}$. 

\noindent Then
 $
\textstyle
qe_{(\sigma,\bm{\lambda})}\in S$ if and only if 
$(\sigma,\bm{\lambda})\in\Lambda=\mC\times(i\mR)^{d}.
$
\end{lemma}
\begin{proof}
Let $K\in \mN\cup\{0\}$ and $q_0,\cdots,q_K\in \mC[\bm{x}]$ be such that $q_K\ne 0$ and 
$$
\textstyle 
q(t,\bm{x})=\sum\limits_{k=0}^{K}t^{k}q_{k}(\bm{x}).
$$
For $0\le k\le K$, let $\tau_k\in \calD'(\mR_t)$ be the regular distribution corresponding to the continuous function $t^ke^{\sigma t}$:
$$
\textstyle 
\tau_k(\varphi):=\int_{\mR}t^ke^{\sigma t}\varphi(t)\,dt\;\text{ for all }\;\varphi \in \calD(\mR_t).
$$
 For $\varphi\in \calD(\mR_t)$, the 
$\varphi$-profile of $q e_{(\sigma,\bm{\lambda})}$ is given by
\begin{equation}
\label{eq:1412262214}
\textstyle 
(qe_{(\sigma,\bm{\lambda})})_\varphi
=\sum\limits_{k=0}^{K}\tau_k(\varphi)q_k e^{\bm{\lambda}\cdot\bm{x}}
\text{ for all }\varphi\in\calD(\mR_t).
\end{equation}

\noindent (`If':)
Let $(\sigma,\bm{\lambda})\in\Lambda$. Then  
$|e^{\bm{\lambda}\cdot\bm{x}}|=1$ for all $\bm{x}\in\mR^d$.
For each $k$ such that $q_k\!\ne\!0$, set $d_k\!=\!\deg q_k$. 
As $q_k$ is a polynomial, there exists $C_k\!>\!0$ such that
$$
|q_k(\bm{x})|\le C_k(1+\|\bm{x}\|)^{d_k}\;\text{ for all }\;\bm{x}\in \mR^d.
$$
So for all $\psi\in\calS(\mR^d)$,
$$
\textstyle 
\begin{array}{rcl}
|\int_{\mR^d}
q_k(\bm{x})e^{\bm{\lambda}\cdot\bm{x}}
\psi(\bm{x})\,d\bm{x}|
\!\!\!&\le&\!\!\! C_k\int_{\mR^d}
(1+\|\bm{x}\|)^{d_k}|\psi(\bm{x})|\,d\bm{x}
\\[0.15cm]
\!\!\!&\le&\!\!\! C_k
(\int_{\mR^d}\frac{1}{(1+\|\bm{x}\|)^{d+1}}\,d\bm{x})\;
N_{m_k}(\psi),
\end{array}
$$
where $m_k:=d_k+d+1$, and the integral is finite. Thus
$q_ke^{\bm{\lambda}\cdot\bm{x}}\in\calS'(\mR^d)$ for each $k$. (If $q_k=0$, then $q_ke^{\bm{\lambda}\cdot \bm{x}}=0\in \calS'(\mR^d)$.) 
It follows from \eqref{eq:1412262214} that every $\varphi$-profile
$(qe_{(\sigma,\bm{\lambda})})_\varphi$ belongs to
$\calS'(\mR^d)$. Moreover, if 
$\psi\in\calS(\mR^d)$, then the map
$$
\textstyle 
\calD(\mR_t)\owns \varphi\mapsto
\langle(q e_{(\sigma,\bm{\lambda})})_\varphi,\psi\rangle
=
\sum\limits_{k=0}^{K}
\langle q_ke^{\bm{\lambda}\cdot\bm{x}},\psi\rangle \, \tau_k(\varphi)
$$
is continuous on $\calD(\mR_t)$. By the definition of the weak dual
topology on $\calS'(\mR^d)$, we conclude that 
$qe_{(\sigma,\bm{\lambda})}\in S$.

\smallskip

\noindent (`Only if':) 
We prove the contrapositive statement. Suppose that 
$(\sigma,\bm{\lambda})\notin\Lambda$. Then $\bm{\lambda}=\bm{\alpha}+i\bm{\mu}$, 
 where $\bm{\alpha}:=\operatorname{Re}\bm{\lambda}\ne\bm{0}$, and  
 $\bm{\mu}\in\mR^d$.

We claim that $q_Ke^{\bm{\lambda}\cdot\bm{x}}\notin\calS'(\mR^d)$. 
Otherwise, since multiplication by a smooth function whose partial derivatives all grow at most polynomially preserves $\mathcal S'(\mathbb R^d)$, 
and as $e^{-i\bm\mu\cdot\bm x}$ is such a function, we would obtain
 $$
\textstyle
q_K e^{\bm\alpha\cdot\bm x}
=
e^{-i\bm\mu\cdot\bm x}
(q_K e^{\bm\lambda\cdot\bm x})
\in\mathcal S'(\mathbb R^d),
$$ 
contradicting Lemma~\ref{lem:notempered}.

Next, we show that $\tau_0,\cdots,\tau_K$ are linearly independent in $\calD'(\mR)$. Suppose
$$
\textstyle 
\sum\limits_{k=0}^{K}a_k\tau_k=0
$$
for some $a_0,\cdots,a_K\in\mC$. Set 
 $
\textstyle p(t):=\sum\limits_{k=0}^{K}a_kt^k. 
$ 
Then
$$
\textstyle 
\int_{\mR}p(t)e^{\sigma t}\varphi(t)\,dt=0
\text{ for all }\varphi\in\calD(\mR_t).
$$
So the continuous function $p(t)e^{\sigma t}$ defines the zero
distribution, and must therefore vanish identically. Since
$e^{\sigma t}$ is pointwise nonzero, we obtain $p\equiv0$, and hence
$a_0=\cdots=a_K=0$.

Consider the linear map $\bm{\tau}:\calD(\mR_t)\to\mC^{K+1}$ given by 
$$
\bm{\tau}(\varphi):=(\tau_0(\varphi),\cdots,\tau_K(\varphi)) \text{ for all }\varphi \in \calD(\mR_t). 
$$
By the linear independence of $\tau_0,\cdots, \tau_K$, this map is surjective. (Indeed, otherwise, its image would be 
 contained in a proper subspace, and so in the kernel of a nonzero linear functional $(a_{0},\cdots,a_{K})$ on $\mC^{K+1}$, yielding a nontrivial linear relation among $\tau_0,\cdots,\tau_K$.) Thus there exists a $\varphi_*\in\calD(\mR_t)$ such that
$\bm{\tau}(\varphi_*)=(0,\cdots,0,1).
$ 
It follows from \eqref{eq:1412262214} that
$$
(qe_{(\sigma,\bm{\lambda})})_{\varphi_*}
=q_Ke^{\bm{\lambda}\cdot\bm{x}},
$$
which does not belong to $\calS'(\mR^d)$. Consequently,
$qe_{(\sigma,\bm{\lambda})}\not\in S$.
\end{proof}

\subsection*{Spatial Fourier transform}\label{ss:FT} $\;$

\noindent 
The Fourier transform $\widehat{\cdot}:\calS(\mR^d)\to \calS(\mR^d)$ is defined by 
$$
\textstyle 
\widehat{\psi}(\bm{\xi})=\int_{\mR^d} e^{-i\bm{x}\cdot\bm{\xi}}\psi(\bm{x})\,d\bm{x},\text{ for all }\bm{\xi}\in \mR^d,\text{ and all }\psi\in \calS(\mR^d).
$$
The Fourier transform is a topological vector space isomorphism on $\calS(\mR^d)$, and for $\psi \in \calS(\mR^d)$, we have 
$$
\textstyle
\psi(\bm{x})
=\frac{1}{(2\pi)^d}
\int_{\mathbb R^d}e^{i\bm{x}\cdot\bm{\xi}}\widehat{\psi}(\bm{\xi})\,d\bm{\xi},\text{ for all }\bm{x}\in \mR^d.
$$
The Fourier transform on $\calS(\mR^d)$ induces by transposition a Fourier transform on $\calS'(\mR^d)$ as follows:
$$
\langle \widehat{w},\psi\rangle:=\langle w,\widehat{\psi}\rangle 
\text{ for all }\psi\in \calS(\mR^d)\text{ and all }w\in \calS'(\mR^d).
$$
Then $\widehat{\cdot}:\calS'(\mR^d)\to \calS'(\mR^d)$ is a topological vector space isomorphism. 
Moreover, 
$$
\textstyle \widehat{\partial_{x_{j}}w}=i\xi_{j}\widehat{w}, \text{ for all }j\in \{1,\cdots, d\},
$$
where
$\bm{\xi}=(\xi_{1},\cdots,\xi_{d})$ denotes the variable of the transformed
space. 

The Fourier transform on $\calS'(\mR^d)$ can be applied to the evaluation of elements of $S$ at 
each test function $\varphi$, that is,
$$
\textstyle
\widehat{u}(\varphi):=\widehat{u(\varphi)}
\text{ for all }\varphi\in
\calD(\mR_{t}),\text{ and all } u\in S.
$$
As the Fourier transform is a continuous linear bijection of
$(\calS'(\mR^{d}),\sigma(\calS',\calS))$ onto itself with continuous inverse,
we have $\widehat{u}\in S$, and the map $\widehat{\cdot}:S\to S$ is a topological
vector space isomorphism. We call this the {\em spatial Fourier transform} on $S$. 
For all $u\in S$, we have 
$$
\textstyle 
\begin{array}{rcl}
\widehat{\partial_t u}\!\!\!&=&\!\!\!\partial_t \widehat{u},\\[0.1cm]
\widehat{\partial_{x_j} u}\!\!\!&=&\!\!\!i\xi_{j} \widehat{u} \text{ for all }j\in \{1,\cdots, d\},
\end{array}
$$
and so for every $p\in R$,
$$
\textstyle
\widehat{p(\dt,\dbx)u}=p(\dt,i\bm{\xi})\widehat{u}.
$$
In particular, $p(\dt,\dbx)u=0$ if and only if 
$p(\dt,i\bm{\xi})\widehat{u}=0$ in $S$. (Heuristically, this is a family of
ordinary differential equations in $t$, parametrised by $\bm{\xi}\in\mR^{d}$.
However, since $\widehat{u}(\varphi)$ is in general a distribution in
$\bm{\xi}$ rather than a function, it cannot be evaluated at individual
points $\bm{\xi}$.)

\begin{spacing}{1.15}
 In \S\ref{sec:vanish}, we will work with $\widehat{u}$ as a
distribution on $\mR_{t}\times\mR^{d}_{\bm{\xi}}$, in order to use  the structure of distributions on $\mR^{1+d}$ supported on submanifolds. The following result makes this possible.
\end{spacing}
\vspace{-0.1cm}

\begin{lemma}\label{lem:kernel}
Let $u\in S$. Then$\;\!:$
\begin{enumerate}
\item[{\em (1)}] There exists a unique
$K_{u}\in\calD'(\mR_{t}\times\mR^{d}_{\bm{\xi}})$ such that

\noindent $
\langle K_{u},\varphi\otimes\psi\rangle
=\langle\widehat{u}(\varphi),\psi\rangle
\text{ for all }\varphi\in\calD(\mR_{t})\text{ and all }
\psi\in\calD(\mR^{d}_{\bm{\xi}}).
$

\smallskip

\item[{\em (2)}] If $p(\dt,i\bm{\xi})\widehat{u}=0$ for some $p\in R,$ then
$p(\dt,i\bm{\xi})K_{u}=0$.

\smallskip 

\item[{\em (3)}] If $K_{u}=0,$ then $u=0$.
\end{enumerate}
\end{lemma}
\begin{proof}
(1) The bilinear map
$B:\calD(\mR_t)\times\calD(\mR^{d}_{\bm{\xi}})\to\mC$, given by 
$$
\textstyle B(\varphi,\psi):=\langle\widehat{u}(\varphi),\psi\rangle\text{ for all }\varphi\in \calD(\mR_t)\text{ and all }
\psi\in \calD(\mR_{\bm{\xi}}^d),
$$
is separately
continuous. For fixed $\varphi$, the map $\psi\mapsto B(\varphi,\psi)$ is the
restriction of $\widehat{u}(\varphi)\in\calS'(\mR^d)$ to $\calD(\mR^d)$, and the
inclusion $\calD(\mR^d)\hookrightarrow\calS(\mR^d)$ is continuous. For fixed
$\psi$, the map $\varphi\mapsto B(\varphi,\psi)$ is the composition of the
continuous map $\widehat{u}:\calD(\mR_t)\to(\calS'(\mR^d),\sigma(\calS',\calS))$
with evaluation at $\psi$, which is continuous on
$(\calS'(\mR^d),\sigma(\calS',\calS))$. It follows from the Schwartz kernel theorem (see,
e.g., \cite[Theorem~51.7]{Treves}) that there exists a unique
$K_{u}\in\calD'(\mR_{t}\times\mR^{d}_{\bm{\xi}})$ with
$\langle K_{u},\varphi\otimes\psi\rangle=B(\varphi,\psi)$ for all $\varphi\in \calD(\mR_t)$ and all $\psi\in \calD(\mR_{\bm{\xi}}^d)$.

\smallskip

\noindent (2) Let 
 $
\textstyle p=\sum\limits_{k=0}^{m}T^{k}a_{k},
$ 
where 
$a_0,\cdots, a_{m}\in\mC[X_{1},\cdots,X_{d}]$. 
Then 
$$
\textstyle 
p(\dt,i\bm{\xi})=\sum\limits_{k=0}^{m}a_{k}(i\bm{\xi})\,\dt^{k}.
$$
Since we have  $(\dt^{k} \widehat{u})(\varphi)=(-1)^{k}\widehat{u}(\varphi^{(k)})$ and
$(a_k(i\bm{\xi})\widehat{u})(\varphi)=a_k(i\bm{\xi})(\widehat{u}(\varphi))$ for all $\varphi\in\calD(\mR_t)$, we obtain 
for all $\psi\in\calD(\mR^d_{\bm{\xi}})$ that 
$$
\textstyle 
\begin{array}{rcl}
\langle p(\dt,i\bm{\xi})K_{u},\varphi\otimes\psi\rangle
\!\!\!&=&\!\!\!\sum\limits_{k=0}^{m}(-1)^{k}
\langle K_{u},\varphi^{(k)}\otimes a_{k}(i\bm{\xi})\psi\rangle
\\[0.1cm]
\!\!\!&=&\!\!\!\sum\limits_{k=0}^{m}(-1)^{k}
\langle \widehat{u}(\varphi^{(k)}),a_{k}(i\bm{\xi})\psi\rangle\\[0.1cm]
\!\!\!&=&\!\!\!\sum\limits_{k=0}^{m}
\langle (a_{k}(i\bm{\xi}) \dt^{k}\widehat{u})(\varphi),\psi\rangle
=\langle (p(\dt,i\bm{\xi})\widehat{u})(\varphi),\psi\rangle=0.
\end{array}
$$
As the linear span of $\{\varphi\otimes\psi\}$ is dense in
$\calD(\mR_{t}\times\mR^{d}_{\bm{\xi}})$,   $p(\dt,i\bm{\xi})K_{u}=0$.

\smallskip 

\noindent (3) Let $K_{u}=0$ and $\varphi\in\calD(\mR_t)$. Then
$\langle\widehat{u}(\varphi),\psi\rangle=0$ for all
$\psi\in\calD(\mR^{d})$. Since $\widehat{u}(\varphi)\in\calS'(\mR^d)$ and
$\calD(\mR^d)$ is dense in $\calS(\mR^d)$, it follows that
 $
\textstyle \widehat{u(\varphi)}=\widehat{u}(\varphi)=0.
$ 
By the injectivity of the
Fourier transform on $\calS'(\mR^d)$, $u(\varphi)=0$. As $\varphi$ was
arbitrary, $u=0$.
\end{proof}

\subsection*{Nullstellensatz, Krull's theorem, and primary decomposition}\label{app:alg}$\;$

\noindent 
We refer the reader to \cite{AM}, \cite{CLO}, \cite{Eisenbud} for background on algebraic geometry and commutative algebra. 
Here we recall a few results that will be used later. 

\begin{theorem}[Hilbert's Nullstellensatz\footnote{See, e.g., \cite[Ch.~7, Exercise~14]{AM}, \cite[Ch.~4, \S1, Theorems~1, 2]{CLO}, or \cite[Ch.~1, Theorem~1.6]{Eisenbud}.}]\label{thm:HNS}$\;$

 \noindent
If $\mfi$ is an ideal of $\mC[Z_{1},\cdots,Z_{N}]$ such that
$\calV(\mfi)\!=\!\emptyset,$ then $\mfi\!=\!\mC[Z_{1},\cdots,Z_{N}]$.

\noindent More generally$,$ $\calI(\calV(\mfi))=\sqrt{\mfi}$.
\end{theorem}

\noindent For ideals $I,J$ of a commutative ring $A$, the {\em product} $IJ$ is the ideal
of $A$ generated by all products $ab$ with $a\in I$ and $b\in J$, that is, the
set of all finite sums of such products. For $k\in\mN$, the {\em power} $I^{k}$
is defined by $I^{1}:= I$ and $I^{k+1}:=I^{k}$ for all $k\in \mN$. 
Similarly, for an $A$-module $Q$, $IQ$ denotes the submodule of $Q$ consisting of all finite sums of
elements $aq$ with $a\in I$ and $q\in Q$.

\begin{theorem}[Krull's intersection theorem\footnote{See, e.g., 
\cite[Corollary~10.19]{AM} or \cite[Corollary~5.4]{Eisenbud}.}]\label{thm:krull}$\;$

\noindent Let $A$ be a Noetherian ring$,$ $\mathfrak{a}$ an ideal of $A,$ and $Q$ a
finitely generated $A$-module. 
 If $q\in\bigcap\limits_{k\in \mN}\mathfrak{a}^{k}Q,$ then
there exists an $a\in\mathfrak{a}$ such that $(1+a)q=0$.
\end{theorem}

\noindent If $L$ is an $R$-module and $P,Q$ are submodules of
$L$, then
$$
\textstyle 
(P\!:\!Q):=\{p\in R\;|\;p\;\!Q\subset P\}
$$
is an ideal of $R$. If $v\in L$, then $(P\!:\!v):=(P\!:\!Rv)
=\{p\in R\;|\;pv\in P\}$. If $L:=R^{n}$, $M$ is a submodule of $R^n$, and $r\in R^n$, then the definition of $(M\!:\!r)$ just given agrees with the one defined earlier on p.\pageref{912261443}.

Let $L$ be an $R$-module. An element $p\in R$ induces a map $\Phi_p:L\to L$, given by $\Phi_p(v)=p\cdot v$ for all $v\in L$. The element $p$ is:
\begin{itemize}
    \item[${\scaleobj{0.81}{\bullet}}$] a {\em zero divisor on $L$} if the map $\Phi_p$
 is not injective, that is, there exists a $v_*\in L\setminus \{0\}$ such that $p\cdot v_*=0$.
\item[${\scaleobj{0.81}{\bullet}}$] 
 {\em nilpotent on $L$} if there exists a $k\in \mN$ such that $p^{k}L=\{0\}$.
\end{itemize} 
A submodule $Q$ of $R^{n}$ is
{\em primary} if 
\begin{itemize}
    \item[${\scaleobj{0.81}{\bullet}}$] $Q\ne R^{n}$, and 
    \item[${\scaleobj{0.81}{\bullet}}$] every zero divisor on $R^{n}/Q$ is nilpotent on $R^{n}/Q$. 
    \end{itemize}
If $n\!=\!1$, then a primary submodule $\mfq$ of $R$ is called a {\em primary ideal} (that is, $\mfq\ne R$, and whenever $ab\in\mfq$ with $b\notin\mfq$, we have
$a^{k}\in\mfq$ for some $k\in\mN$).

The {\em radical} of a submodule $Q$ of $R^{n}$ is the ideal
$$
\sqrt{(Q\!:\!R^{n})}=\{p\in R\;|\;p^{k}R^{n}\subset Q\text{ for some }k\in\mN\}.
$$
When $n\!=\!1$, we have $(Q\!:\!R)=Q$, so this agrees with the radical of an ideal
defined earlier. If $Q$ is primary, then $(Q\!:\!R^{n})$ is a primary ideal,
and its radical $\mfp:=\sqrt{(Q\!:\!R^{n})}$ is a prime ideal (see, e.g., \cite[Ch.~4, Exercise~21]{AM}). 
We then say that $Q$ is
{\em $\mfp$-primary}.

Let $M$ be a submodule of $R^{n}$. A prime
ideal $\mfp$ of $R$ is an {\em associated prime} of $R^{n}/M$ if
$\mfp=(M\!:\!r)$ for some $r\in R^{n}$.

 A {\em primary decomposition} of a
submodule $M$ of $R^{n}$ is a representation $M=Q_{1}\cap\cdots\cap Q_{\nu}$ 
of $M$ as a finite intersection of primary submodules $Q_{i}$ of $R^{n}$. 
Define 
 $
\textstyle \mfp_{i}:=\sqrt{(Q_{i}\!:\!R^{n})}$ for $i\in \{1,\cdots,\nu\}.
$  
The decomposition $M=Q_{1}\cap\cdots\cap Q_{\nu}$ is called {\em irredundant} if
\begin{itemize}
\item[${\scaleobj{0.81}{\bullet}}$] the prime ideals $\mfp_{1},\cdots,\mfp_{\nu}$ are distinct, and
\item[${\scaleobj{0.81}{\bullet}}$] no $Q_{i}$ can be omitted, that is,
$\bigcap\limits_{j\ne i}Q_{j}\not\subset Q_{i}$ for each $i\in\{1,\cdots,\nu\}$.
\end{itemize}

\begin{theorem}[Primary decomposition of submodules\footnote{See, e.g., \cite[Chapter~3]{Eisenbud}, or \cite[Chapter~4, Exercises~20--23]{AM}.}]\label{thm:primdecmod}
$\;$ 

\noindent 
Every proper submodule $M$ of $R^{n}$ has an irredundant primary
decomposition $M=Q_{1}\cap\cdots\cap Q_{\nu},$ where $Q_{i}$ is
$\mfp_{i}$-primary$,$ that is$,$ $\mfp_{i}=\sqrt{(Q_{i}\!:\!R^{n})}$. 
Moreover$,$ the set $\{\mfp_{1},\cdots,\mfp_{\nu}\}$ is independent of the decomposition$,$ 
and is the set of associated primes of $R^{n}/M$. If $Q$ is $\mfp$-primary
and $r\in R^{n}\setminus Q,$ then $(Q\!:\!r)$ is a $\mfp$-primary ideal. In
particular$,$ $\sqrt{(Q\!:\!r)}=\mfp$.
\end{theorem}

\subsection*{Distributions on submanifolds, and semialgebraic sets}\label{app:an}$\;$

\noindent The following result, which was also used in \cite{SasaneIsrael}, will play a
crucial role in the proof of Lemma~\ref{lem:jets}.

\begin{theorem}[Distributions supported on a submanifold]\label{thm:structure}
Suppose that$\;\!:$
\begin{itemize}
    \item[${\scaleobj{0.81}{\bullet}}$] $\Omega\subset\mR^{N}$ is open$,$
    \item[${\scaleobj{0.81}{\bullet}}$] $\Sigma\subset\Omega$ is a closed
$C^{\infty}$ submanifold of codimension $\kappa,$
\item[${\scaleobj{0.81}{\bullet}}$] $u\in\calD'(\Omega)$ and $\supp u\subset\Sigma,$
\item[${\scaleobj{0.81}{\bullet}}$] $V'\subset\mR^{N-\kappa}$
and $V''\subset\mR^{\kappa}$ are open$,$ such that  $\bm{0}\in V'',$ and the local
coordinates $(\bm{y},\bm{z})\in V'\times V''$ are given on an open subset of $\Omega$ in
which $\Sigma$ corresponds to $V'\times\{\bm{0}\}$.  
\end{itemize}
$($Every point of $\Sigma$ has a neighbourhood on which local coordinates
$(\bm{y},\bm{z})$ in $ V'\!\times\! V''$ as above exist. We identify $u$ with its
expression in them.$)$ 
   
   \noindent Then for every relatively compact open subset $W'$ of $V',$
there exist $N_{0}\in\mN$ and distributions $u_{\bm{\alpha}}\in\calD'(W')$ for
$|\bm{\alpha}|\le N_{0},$ such that
$$
\textstyle
u=\sum\limits_{|\bm{\alpha}|\le N_{0}}\partial_{\bm{z}}^{\bm{\alpha}}\delta_{\bm{0}}(\bm{z})
\otimes u_{\bm{\alpha}}\;\;\text{\em on }W'\times V''.
$$
The $u_{\bm{\alpha}}$ are uniquely determined by $u$. In general$,$  $N_{0}$ depends
on $W',$ since $u$ need not have finite order on all of $\Omega$.
\end{theorem}

\noindent Here, $\delta_{\bm{0}}$ denotes the Dirac distribution on $V''$ at
$\bm{0}$, that is, $\langle\delta_{\bm{0}},\chi\rangle=\chi(\bm{0})$ for
all $\chi\in\calD(V'')$, and so
$\langle\partial_{\bm{z}}^{\bm{\alpha}}\delta_{\bm{0}},\chi\rangle
=(-1)^{|\bm{\alpha}|}(\partial_{\bm{z}}^{\bm{\alpha}}\chi)(\bm{0})$. 
Also, the tensor product is determined by
$\langle\partial_{\bm{z}}^{\bm{\alpha}}\delta_{\bm{0}}(\bm{z})\otimes
u_{\bm{\alpha}},\psi\otimes\chi\rangle
=\langle u_{\bm{\alpha}},\psi\rangle\,
\langle\partial_{\bm{z}}^{\bm{\alpha}}\delta_{\bm{0}},\chi\rangle$
for all $\psi\in\calD(W')$ and all $\chi\in\calD(V'')$.

\begin{proof}
See \cite[Chapter~III, \S10, Th\'eor\`eme~XXXVII]{Schwartz}. For a
distribution with compact support contained in a linear subspace, see also
\cite[Theorem~2.3.5]{HormanderI}. The case stated here reduces to that one by
multiplying $u$ by a cutoff function equal to $1$ on a neighbourhood of
$\overline{W'}\times\{\bm{0}\}$.

 For uniqueness, let $\psi\in\calD(W')$, and $\chi\in\calD(V'')$
with $\chi=1$ near $\bm{0}$. For every multi-index $\bm{\beta}$, we have
$\partial_{\bm{z}}^{\bm{\alpha}}({\bm{z}}^{\bm{\beta}}\chi)(\bm{0})\!=\!\partial_{\bm{z}}^{\bm{\alpha}}{\bm{z}}^{\bm{\beta}}(\bm{0})$, 
and this is $\bm{\beta}!$ if $\bm{\alpha} \!=\! \bm{\beta}$, and $0$ otherwise. Thus 
$$
\textstyle
\langle u,\psi\otimes \bm{z}^{\bm{\beta}}\chi\rangle
=\sum\limits_{|\bm{\alpha}|\le N_{0}}(-1)^{|\bm{\alpha}|}
(\partial_{\bm{z}}^{\bm{\alpha}}(\bm{z}^{\bm{\beta}}\chi))(\bm{0})\langle u_{\bm{\alpha}},\psi\rangle
=(-1)^{|\bm{\beta}|}\bm{\beta}!\langle u_{\bm{\beta}},\psi\rangle
$$
for $|\bm{\beta}|\le N_{0}$. Hence each $u_{\bm{\beta}}$ is determined by $u$. 
\end{proof}

\noindent 
An {\em affine variety} in $\mC^{N}$ is a set of the form $\calV(J)$, where
$J\subset\mC[Z_{1},\cdots,Z_{N}]$. A {\em subvariety} of an affine variety
$Y$ is an affine variety contained in $Y$, and it is called {\em proper} if it is not
equal to $Y$. An affine variety $Y\ne\emptyset$ is {\em irreducible} if it is
not the union of two proper subvarieties. Every affine variety $Y$ is a finite union
$Y=Y_{1}\cup\cdots\cup Y_{m}$ of irreducible subvarieties with
$Y_{i}\not\subset Y_{j}$ for $i\ne j$. The $Y_{i}$ are uniquely determined by
$Y$ up to order, and are called its {\em irreducible components}
(see, e.g., \cite[Ch.~4, \S6]{CLO}). 
The {\em dimension}\footnote{This is the
usual (Krull) dimension of $Y$ with respect to the Zariski topology (see, e.g.,
\cite[Ch.~I, \S1]{Hartshorne}).} of a nonempty affine variety is the largest $k$ for which
there is a chain 
$$
\textstyle Y_{0}\subsetneq Y_{1}\subsetneq\cdots\subsetneq Y_{k}
$$
of
irreducible subvarieties of it, and
we define $\dimm\emptyset=-1$. 
If $Y$ is an irreducible affine variety and $Y'$ is a proper subvariety of
$Y$, then 
$$
\textstyle \dimm Y'<\dimm Y,
$$
since any chain of irreducible subvarieties of $Y'$ can be extended by $Y$.

For $E\subset\mC^{N}$, the {\em Zariski closure} of $E$ is the affine variety
$\calV(\calI(E))$. It is the smallest affine variety containing $E$
(see, e.g., \cite[Ch.~4, \S4]{CLO}). If $E\subset Y$ and the Zariski closure of $E$ is
$Y$, then $E$ is said to be {\em Zariski dense} in $Y$. 

A set $A\subset\mR^{N}$ is {\em semialgebraic} if it is a finite union of
sets of the form
 $$
\textstyle
\{\bm{x}\in\mR^{N}\;|\;f(\bm{x})=0,\;g_{1}(\bm{x})>0,\cdots,g_{m}(\bm{x})>0\},
$$ 
where $f,g_{1},\cdots,g_{m}\in\mR[Z_{1},\cdots,Z_{N}]$
(see, e.g., \cite[\S2.1]{BCR}). 
For a semialgebraic set $A\subset\mR^{N}$, let
$\calI_{\mR}(A):=\{f\in\mR[Z_{1},\cdots,Z_{N}]\;|\;f(\bm{x})=0\text{ for all }\bm{x}\in A\}$.
The quotient ring $\calP(A):=\mR[Z_{1},\cdots,Z_{N}]/\calI_{\mR}(A)$ is called
the {\em ring of polynomial functions on $A$}. Recall from \cite[Definition~2.8.1]{BCR} that the {\em dimension} $\dimm A$ of
a nonempty semialgebraic set $A$ is the Krull dimension of $\calP(A)$, that is,
the largest $k$ for which there is a chain
$\mfp_{0}\subsetneq\mfp_{1}\subsetneq\cdots\subsetneq\mfp_{k}$ of prime ideals
of $\calP(A)$,   
and we define
$\dimm\emptyset=-1$.  

\begin{theorem}[Dimension of semialgebraic sets]\label{thm:dims}
$\;$

\noindent Let $A\subset\mR^{N}$ be semialgebraic$,$ and regard $A$ as a subset of
$\mC^{N}$. 
Then$\;\!:$
\begin{enumerate}
\item[{\em (1)}] $\dimm A$ equals the dimension of the Zariski closure of $A$
in $\mC^{N}$.
\item[{\em (2)}] The closure $\ol{A}$ of $A$ in $\mR^{N}$ with respect to the
Euclidean topology is semialgebraic$,$ and $\dimm\ol{A}=\dimm A$.
\item[{\em (3)}] A finite union of semialgebraic sets has the maximum of their
dimensions.
\end{enumerate}
\end{theorem}
\begin{proof}
\noindent (1) Let 
$\calI(A)\subset\mC[Z_{1},\cdots,Z_{N}]$ be the ideal of complex polynomials vanishing on $A\subset \mC^{N}$. 
The Zariski closure of $A$ in $\mC^{N}$ is $\calV(\calI(A))$. The dimension (as an affine variety) of $\calV(\calI(A))$ 
 is the Krull dimension of $\calO:=\mC[Z_{1},\cdots,Z_{N}]/\calI(A)$, 
 as there is an inclusion-reversing correspondence between the prime ideals of $\calO$ and the irreducible subvarieties of $\calV(\calI(A))$ 
 (see, e.g., \cite[Ch.~4, \S5, Corollary~4]{CLO}). By definition,
$\dimm A$ is the Krull dimension of $\calP(A)$. We show that the Krull dimensions of $\calO$ and $\calP(A)$ coincide. 
Define $\psi:\calP(A)\to\calO$ by
$\psi(f+\calI_{\mR}(A))=f+\calI(A)$ for all $f\in\mR[Z_{1},\cdots,Z_{N}]$. Then $\psi$ is a
well-defined ring homomorphism (as $\calI_{\mR}(A)\subset\calI(A)$), and 
injective (as any real polynomial $p\in \calI(A)$ vanishes on $A$, and so $p\in \calI_{\mR}(A)$). Every complex polynomial is of the form $f+ig$ for some 
 real polynomials $f,g$, and so every element of
$\calO$ is of the form $x=\psi(a)+i\psi(b)$ for some
$a,b\in\calP(A)$. As $x$ satisfies the monic equation $(x-\psi(a))^{2}+\psi(b)^{2}=0$ over $\psi(\calP(A))$, 
$\calO$ is integral over $\psi(\calP(A))$. By
\cite[Proposition~9.2]{Eisenbud} (applied with the ideal $I=0$), we obtain
$
\dimm \calO=\dimm(\calP(A)/\ker\psi)=\dimm\calP(A)
$. Consequently, $\dimm A=\dimm\calP(A)=\dimm\calO$, which is the dimension (as an affine variety) of the
Zariski closure $\calV(\calI(A))$ of $A$ in $\mC^{N}$.

\smallskip

\noindent (2) See \cite[Prop.~2.2.2]{BCR} for the semialgebraicity of
$\ol{A}$. Then $\ol{A}\setminus A$ is semialgebraic, and
$\ol{A}=A\cup(\ol{A}\setminus A)$. By
\cite[Propositions~2.8.5(i) and 2.8.13]{BCR},
$\dimm\ol{A}\!=\!\max\{\dimm A,\dimm(\ol{A}\setminus A)\}\!=\!\dimm A$.

\smallskip

\noindent (3) See \cite[Proposition~2.8.5(i)]{BCR}.
\end{proof}

\noindent We will also need the following consequence of the
decomposition of a semialgebraic set into finitely many semialgebraic
$C^{\infty}$ submanifolds \cite[Prop.~2.9.10]{BCR}, together with
\cite[Propositions~2.8.5(i), 2.8.13, and 2.8.14]{BCR}.

\begin{theorem}[Smooth points]\label{thm:strat}
Let $A\subset\mR^{N}$ be a nonempty semialgebraic set. Then there exists a
semialgebraic set $B\subset A$ with $\dimm B<\dimm A$ such that every point of
$A\setminus B$ has a neighbourhood in which $A$ coincides with a $C^{\infty}$
submanifold of $\mR^{N}$.
\end{theorem}

\begin{proof}
By \cite[Proposition~2.9.10]{BCR}, $A$ is the disjoint union of finitely
many semialgebraic $C^{\infty}$ submanifolds of $\mR^{N}$, say $C_{1},\cdots,C_{m}$.
It follows from \cite[Propositions~2.8.5(i) and 2.8.14]{BCR} that 
$d_A\!:=\!\dimm A$ is the largest amongst the dimensions of the sets $C_1,\cdots, C_m$. Let 
$$
\textstyle 
\begin{array}{rcl}
J_{<}\!\!\!&:=&\!\!\!\{j\;|\;\dimm C_{j}<d_A\},\text{ and}\\[0.1cm]
J_{=}\!\!\!&:=&\!\!\!\{j\;|\;\dimm C_{j}=d_A\}. 
\end{array}
$$
Set (with the closures being taken in $\mR^N$ with the Euclidean topology) 
$$
\textstyle
B:=\pmb{(}A\cap\bigcup\limits_{j\in J_{<}}\ol{C_{j}}\pmb{)}\cup
\pmb{(}A\cap\bigcup\limits_{j\in J_{=}}(\ol{C_{j}}\setminus C_{j})\pmb{)}.
$$ 
Then $B$ is
semialgebraic by \cite[Proposition~2.2.2]{BCR}. 
Moreover, $\dimm B<d_A$. Indeed, for $j\!\in \!J_{<}$, Theorem~\ref{thm:dims}(2) gives $\dimm\ol{C_{j}}\!=\!\dimm C_{j}<d_A$, and for $j\!\in\! J_{=}$, we have by
\cite[Proposition~2.8.13]{BCR} that 
$\dimm(\ol{C_{j}}\setminus C_{j})\!<\!\dimm C_{j}\!=\!d_A$.  As $B$ is contained in the finite
union of these sets, \cite[Proposition~2.8.5(i)]{BCR} gives $\dimm B\!<\!d_A$.
Let $\bm{x}\!\in\! A\setminus B$, and $i$ be the index such that 
$\bm{x}\!\in\! C_{i}$. If $i\!\in\! J_{<}$, then $\bm{x}\!\in\! A\cap\ol{C_{i}}\subset B$,
which is impossible. So $i\!\in \!J_{=}$. Let $j\!\ne\! i$. If $j\!\in\! J_{<}$, then
$\bm{x}\!\notin\!\ol{C_{j}}$ (because $\bm{x}\!\notin\! B$). If $j\!\in \!J_{=}$, then
$\bm{x}\!\notin\! C_{j}$ (since the $C_{k}$ are pairwise disjoint), and
$\bm{x}\!\notin\!\ol{C_{j}}\setminus C_{j}$ (as $\bm{x}\!\notin\! B$).  
Thus $\bm{x}\!\notin\!\ol{C_{j}}$ for all $j\!\ne\! i$. Since there are only finitely
many $C_{j}$,  $\bm{x}$ has an open neighbourhood $V$ with
$V\cap\ol{C_{j}}\!=\!\emptyset$ for all $j\!\ne\! i$.
As $A\!=\!C_{1}\cup\cdots\cup C_{m}$, we have $A\cap V\!=\!C_{i}\cap V$. Since $V$ is
open, $C_{i}\cap V$ is an open subset of the $C^{\infty}$ submanifold $C_{i}$.
Consequently, $A\cap V\!=\!C_{i}\cap V$ is a $C^{\infty}$ submanifold of $\mR^{N}$.
\end{proof}

 \section{The vanishing theorem}\label{sec:vanish}

 \noindent In this section we prove Theorem~\ref{thm:vanish}, which
 will be used to show the inclusion $\{r\!\in\! R^{n}\;|\;\calV(M\!:\!r)\cap\Lambda \!=\!\emptyset\}\subset \cl_{S}(M)$ in Theorem~\ref{thm:A}. 

 \begin{theorem}\label{thm:vanish}
 Let $\mfi$ be an ideal of $R$ such that $\calV(\mfi)\cap\Lambda=\emptyset$.

 \noindent 
 If $u\in S$ satisfies $p(\dt,\dbx)u=0$ for all $p\in\mfi,$ then $u=0$.
 \end{theorem}

 \goodbreak

\noindent The idea behind the proof is as follows. By the spatial Fourier transform and
Lemma~\ref{lem:kernel}, it suffices to show that a distribution $U$ on
$\mR_{t}\times\mR^{d}_{\bm{\xi}}$ with $p(\dt,i\bm{\xi})U=0$ for all
$p\in\mfi$ vanishes. We prove this more generally when $\supp U\subset\mR\times Z$
for a closed semialgebraic set $Z\subset\mR^{d}$
(Proposition~\ref{prop:descent}), by induction on $\dimm Z$. Near most points
$\bm{\xi}$ of $Z$, an algebraic lemma (Lemma~\ref{lem:generic}) provides an
element $c+\sum_{k}h_{k}b_{k}$ of $\mfi$, where $c$ is a polynomial in the
spatial variables alone with $c(i\bm{\xi})\ne0$, and the $b_{k}$ vanish on $iZ$
near $i\bm{\xi}$. An analytic lemma (Lemma~\ref{lem:jets}) then shows that $U$
vanishes near such points. The remaining points lie in a closed semialgebraic
set of smaller dimension, to which the induction hypothesis applies.

\begin{lemma}\label{lem:generic}
Suppose that$\;\!:$ 

\vspace{0.039cm}

\noindent ${\scaleobj{0.81}{\bullet}}$ $Y\subset\mC^{d}$ is an irreducible affine variety$,$ with vanishing ideal 

\noindent \phantom{${\scaleobj{0.81}{\bullet}}$ }$\calI(Y)=\{q\in \mC[X_1,\cdots, X_d]\;|\;q(\bm{\lambda})=0\text{ for all }\bm{\lambda}\in Y\},$

\vspace{0.039cm} 

\noindent ${\scaleobj{0.81}{\bullet}}$ 
$Z\subset\mR^{d}$ is such
that $iZ:=\{i\bm{\xi}\;|\;\bm{\xi}\in Z\}\subset Y,$ and is Zariski
dense in $Y,$

\vspace{0.039cm}

\noindent ${\scaleobj{0.81}{\bullet}}$ $\mfi$ is an ideal of $R$ such that 
$\calV(\mfi)\cap (\mC\times i Z)=\emptyset$.

\vspace{0.039cm}

\noindent 
Then there exist   $p\in\mfi,$  $K\in \mN,$  $h_1,\cdots,h_K\in R,$  $b_1,\cdots, b_K\in \calI(Y),$ and  $c\in\mC[X_{1},\cdots,X_{d}],$ 
 such that  $c\not \in \calI(Y),$ and
 $$
\textstyle
p=c+\sum\limits_{k=1}^K h_{k}b_{k}.
$$ 
\end{lemma}
\begin{proof}
As $Y$ is irreducible,
$\calI(Y)$ is a prime ideal of $\mC[X_1,\cdots, X_d]$ (see, e.g., \cite[Ch.~4, \S5, Prop.~3]{CLO}). Thus  $\calO:=\mC[X_{1},\cdots,X_{d}]/\calI(Y)$ is an integral domain. Let $F$ be its
field of fractions. 
Let $\pi:\mC[X_{1},\cdots,X_{d}]\to \calO$ be the quotient map. Every $q\in R$ can be written as
$$
\textstyle
q=\sum\limits_{\ell\ge0}q_{\ell}T^{\ell},
$$
where the coefficients $q_{\ell}\in\mC[X_{1},\cdots,X_{d}]$ are uniquely
determined by $q$, and $q_{\ell}=0$ for all but finitely many $\ell$.
Set
$$
\textstyle
\ol{q}:=\sum\limits_{\ell\ge0}\pi(q_{\ell}) T^{\ell}\in \calO[T].
$$
The map $\overline{\cdot}: R\to \calO[T]$ sending elements $q\in R$ to $\ol{q}\in \calO[T]$ is a surjective ring homomorphism. We have
$\ol{q}=0$ if and only if $q_{\ell}\in\calI(Y)$ for all $\ell$. Thus the kernel of $\overline{\cdot}$
is the set of all $q\in R$ whose $T$-coefficients lie in $\calI(Y)$, which is
the ideal of $R$ generated by $\calI(Y)$.
Let $\ol{\mfi}$ denote the image of $\mfi$ under $\overline{\cdot}$. Since
$\overline{\cdot}$ is surjective, $\ol{\mfi}$ is an ideal of $\calO[T]$.

We claim that it suffices to show that $\ol{\mfi}\cap \calO\ne\{0\}$. Indeed, let $p\in\mfi$ such that
$0\ne\ol{p}\in \calO$. Let $c\in\mC[X_{1},\cdots,X_{d}]$ such that
$\ol{c}=\ol{p}$. Then $c\notin\calI(Y)$. Moreover, $p-c$ lies in the kernel of
$\ol{\cdot}$, and so
$$
\textstyle p-c=\sum\limits_{k=1}^{K} h_{k}b_{k}
$$
for some $K\in\mN$, $h_{1},\cdots,h_{K}\in R$ and $b_{1},\cdots,b_{K}\in\calI(Y)$.

\goodbreak 

\noindent 
We now show that $\ol{\mfi}\cap \calO\ne\{0\}$. Suppose on the contrary that $\ol{\mfi}\cap \calO=\{0\}$.
If $\ol{\mfi}=\{0\}$, then every element of $\mfi$ vanishes on $\mC\times Y$,
i.e., $\mC\times Y\subset\calV(\mfi)$. As $Y\ne\emptyset$ and $iZ$ is
Zariski dense in $Y$, we have $iZ\ne\emptyset$. It follows that
$\calV(\mfi)\cap(\mC\times iZ)=\mC\times iZ\ne\emptyset$, a contradiction. So $\ol{\mfi}\ne\{0\}$.

 As $R$ is Noetherian, $\mfi$ is finitely generated. Let $p_{1},\cdots,p_{m}$ generate $\mfi$. Since $\overline{\cdot}$ is
surjective, $\ol{p_{1}},\cdots,\ol{p_{m}}$ generate $\ol{\mfi}$. The ideal of $F[T]$
generated by $\ol{\mfi}$ is principal (as $F[T]$ is a principal ideal domain), say generated by
$\delta\in F[T]$, which can be assumed to be monic. If $\delta=1$, then
$$
\textstyle 1=\sum\limits_{j=1}^{m}\phi_{j}\ol{p_{j}}
$$
for some  $\phi_{1},\cdots, \phi_m\in F[T]$. Multiplying throughout by a common denominator $0\ne a\in \calO$ of
the coefficients of the $\phi_{j}$ gives
$$
\textstyle
a=\sum\limits_{j=1}^{m}(a\phi_{j})\ol{p_{j}}
$$
where $a\phi_{j}\in \calO[T]$ $(1\!\le\! j\!\le\! m)$. So
$a\in\ol{\mfi}\cap \calO$, a contradiction. Thus $\deg_{T}\delta\ge1$.

Since $\ol{p_{j}}$ belongs to the ideal of $F[T]$ generated by $\delta$, there exists 
a unique $s_{j}\in F[T]$ such that  $\ol{p_{j}}=\delta s_{j}$ $(1\!\le\! j\!\le\! m)$. Let $0\ne a_{0}\in \calO$ be
such that $a_{0}$ times each coefficient of $\delta$
and of the $s_{j}$ lies in $\calO$. Let $f\in\mC[X_{1},\cdots,X_{d}]$ be such that
$\pi(f)=a_{0}$. Set
 $
\textstyle
Y_f:=\{\bm{\lambda}\in Y\;|\;f(\bm{\lambda})\ne0\}.
$
(This does not depend on the choice of $f$, since any two choices differ by an
element of $\calI(Y)$, which vanishes on $Y$.) Moreover,
$Y\setminus Y_f=Y\cap\calV(f)=\calV(\calI(Y)\cup\{f\})$ is a subvariety of $Y$.
It is a proper subvariety, because $a_{0}\ne0$ implies $f\notin\calI(Y)$. In particular, $Y_f\ne\emptyset$.

For $\bm{\lambda}\in Y$ and $e\in \calO$, we define $e(\bm{\lambda}):=g(\bm{\lambda})$,
where $g\in\mC[X_{1},\cdots,X_{d}]$ is any polynomial with $\pi(g)=e$. This is
well-defined, since any two such $g$ differ by an element of $\calI(Y)$, which
vanishes at $\bm{\lambda}$. Moreover, the map $\calO\owns e\mapsto e(\bm{\lambda})\in\mC$ is a
ring homomorphism. For
$$
\textstyle \psi=\sum\limits_{\ell\ge0}e_{\ell}T^{\ell}\in \calO[T],
$$
where $e_{\ell}\in \calO$ and $e_{\ell}=0$ for all but finitely many $\ell$, we set
$$
\textstyle
\psi(\cdot,\bm{\lambda}):=\sum\limits_{\ell\ge0}e_{\ell}(\bm{\lambda}) T^{\ell}
\in\mC[T].
$$
Then $\calO[T]\owns\psi\mapsto\psi(\cdot,\bm{\lambda})\in\mC[T]$ is a ring
homomorphism.
For $\bm{\lambda}\in Y_f$ and $e\in F$ with $a_{0}e\in \calO$, we set
$e(\bm{\lambda}):=(a_{0}e)(\bm{\lambda})/f(\bm{\lambda})$.
This makes sense as $f(\bm{\lambda})\ne0$. Moreover, it agrees with the
previous definition when $e\in \calO$ (since then $(a_{0}e)(\bm{\lambda})=a_{0}(\bm{\lambda})e(\bm{\lambda})=f(\bm{\lambda})e(\bm{\lambda})$).
Write
$$
\textstyle
\delta=\sum\limits_{\ell\ge0}\delta_{\ell}T^{\ell}
\;\text{ and }\;
s_{j}=\sum\limits_{\ell\ge0}s_{j,\ell}T^{\ell}\;\;(1\!\le\! j\!\le\! m),
$$
with $\delta_{\ell},s_{j,\ell}\in F$, all but finitely many of which are $0$.
By the choice of $a_{0}$, we have $a_{0}\delta_{\ell}\in \calO$ and
$a_{0}s_{j,\ell}\in \calO$ for all $j$ and $\ell$. So for $\bm{\lambda}\in Y_f$, the values
$\delta_{\ell}(\bm{\lambda})$ and $s_{j,\ell}(\bm{\lambda})$ are defined, and
we set
$$
\textstyle
\delta(\cdot,\bm{\lambda}):=\sum\limits_{\ell\ge0}\delta_{\ell}(\bm{\lambda}) T^{\ell}
\;\text{ and }\;
s_{j}(\cdot,\bm{\lambda}):=\sum\limits_{\ell\ge0}s_{j,\ell}(\bm{\lambda}) T^{\ell}
\;\;(1\!\le\! j\!\le\! m),
$$
which are elements of $\mC[T]$. Since
$a_{0}^{2} \, \ol{p_{j}}=(a_{0}\delta)(a_{0}s_{j})$ in $\calO[T]$, evaluating at
$\bm{\lambda}$ and dividing by $f(\bm{\lambda})^{2}$ gives
$\ol{p_{j}}(\cdot,\bm{\lambda})=\delta(\cdot,\bm{\lambda}) 
s_{j}(\cdot,\bm{\lambda})$. Moreover, $\delta(\cdot,\bm{\lambda})$ is monic of
degree $\deg_{T}\delta$, as the leading coefficient $1$ of $\delta$
evaluates to $1$.

Fix $\bm{\lambda}\in Y_f$. Then $\delta(\cdot,\bm{\lambda})$ is a monic polynomial in $T$ of
degree $\ge1$, and so it has a root $\sigma\in\mC$. Then
$$
\textstyle
p_{j}(\sigma,\bm{\lambda})=\ol{p_{j}}(\sigma,\bm{\lambda})
=\delta(\sigma,\bm{\lambda})s_{j}(\sigma,\bm{\lambda})=0\;\;(1\!\le\! j\!\le\! m),
$$
where the first equality holds by the definition of
$\ol{p_{j}}(\cdot,\bm{\lambda})$, since $\bm{\lambda}\in Y$. Hence
$(\sigma,\bm{\lambda})\in\calV(\mfi)$.

Suppose $iZ\subset Y\setminus Y_f$. As $Y\setminus Y_f$ is an affine variety, and
as the Zariski closure of $iZ$, which is $Y$, is the smallest affine variety
containing $iZ$, it follows that $Y\subset Y\setminus Y_f$. But this is false as
$Y_f\ne\emptyset$. Hence $iZ\not\subset Y\setminus Y_f$.
Since $iZ\subset Y$, we have $Y_f\cap iZ\ne\emptyset$. Choosing
$\bm{\lambda}\in Y_f\cap iZ$ above gives a point
$(\sigma,\bm{\lambda})\in\calV(\mfi)\cap(\mC\times iZ)$, a contradiction.
\end{proof}

\noindent Lemma~\ref{lem:generic} is purely algebraic-geometric. The following result is
its analytic counterpart, showing how an element of $\mfi$ of the form
provided by Lemma~\ref{lem:generic} forces $U$ to vanish locally. The proof
uses the structure theorem for distributions supported on a submanifold
(Theorem~\ref{thm:structure}).

\begin{lemma}\label{lem:jets}
Suppose that$\;\!:$
\begin{itemize}
    \item[${\scaleobj{0.81}{\bullet}}$] $\Omega\subset\mR^{d}_{\bm{\xi}}$ is open$,$
    \item[${\scaleobj{0.81}{\bullet}}$] $\Sigma\subset\Omega$ is a
closed $C^{\infty}$ submanifold of dimension $m,$
    \item[${\scaleobj{0.81}{\bullet}}$] $U\in\calD'(\mR_{t}\times\Omega)$ and
$\supp U\subset\mR\times\Sigma,$
    \item[${\scaleobj{0.81}{\bullet}}$] $c\in C^{\infty}(\Omega)$ is complex-valued$,$
    \item[${\scaleobj{0.81}{\bullet}}$] $b_{1},\cdots,b_{K}\in C^{\infty}(\Omega)$ are complex-valued and vanish on $\Sigma,$
    \item[${\scaleobj{0.81}{\bullet}}$] $h_{1},\cdots,h_{K}$ are differential operators in $t$ with coefficients that are
 complex-valued smooth functions of $\bm{\xi}$.
\end{itemize}
If
\begin{equation}\label{eq:orderrel}
\textstyle
c(\bm{\xi})U+\sum\limits_{k=1}^{K}(h_{k}(\dt,\bm{\xi}))
(b_{k}(\bm{\xi})U)=0\text{ \em  in }\calD'(\mR\times\Omega),
\end{equation}
then $U=0$ on $\mR\times\{\bm{\xi}\in\Omega\;|\;c(\bm{\xi})\ne0\}$.
\end{lemma}

\begin{proof}
As a distribution vanishes on an open set if it vanishes near each of its
points, it is enough to work locally. So we fix $\bm{\xi}_{0}\in\Omega$ with
$c(\bm{\xi}_{0})\ne0$, and show that there is a neighbourhood $\Omega_{0}$ of $\bm{\xi}_{0}$ such that  $U=0$ on
$\mR\times\Omega_{0}$.
If $\bm{\xi}_{0}\notin\Sigma$, then this holds since $\Sigma$ is closed in
$\Omega$ and $\supp U\subset\mR\times\Sigma$.

Now suppose $\bm{\xi}_{0}\in\Sigma$. Then there exist a neighbourhood $\Omega'\subset\Omega$ of
$\bm{\xi}_{0}$,  open sets $V'\subset\mR^{m}_{\bm{y}}$ and
$V''\subset\mR^{d-m}_{\bm{z}}$ with $\bm{0}\in V''$, and a $C^{\infty}$
diffeomorphism $\kappa:\Omega'\to V'\times V''$ such that
$\kappa(\Sigma\cap\Omega')=V'\times\{\bm{0}\}$. Since $c$ is continuous and $c(\bm{\xi}_{0})\ne0$, we may assume, after
shrinking $V'$ and $V''$ (and $\Omega'$ accordingly), that $c$ has no zeros on
$\Omega'$.

\noindent We now express $U$, $c$, the $b_{k}$, and the coefficients of the $h_{k}$ in the coordinates $(\bm{y},\bm{z})$ as follows. Let $\psi:\mR\times V'\times V''\to\mR\times\Omega'$ be the $C^{\infty}$
diffeomorphism given by
$\psi(t,\bm{y},\bm{z}):=(t,\kappa^{-1}(\bm{y},\bm{z}))$.  Set
$$
\textstyle
\widetilde{U}:=\psi^{*}(U|_{\mR\times\Omega'}),\quad
\widetilde{c}:=c\circ\kappa^{-1},\quad
\widetilde{b}_{k}:=b_{k}\circ\kappa^{-1}\;\;(1\!\le\! k\!\le\! K),
$$
where $\psi^{*}$ denotes the pullback of distributions by $\psi$ (see, e.g.,
\cite[\S6.1]{HormanderI}). Let $\widetilde{h}_{k}$ be the differential
operator in $t$ obtained from $h_{k}$ by composing its coefficients with
$\kappa^{-1}$. The pullback $\psi^{*}$ satisfies
$\psi^{*}(fV)=(f\circ\psi)\psi^{*}V$ for smooth $f$, and it commutes with $\dt$ (as $\psi$ does not
change $t$). So \eqref{eq:orderrel} gives
\begin{equation}
    \label{eq:orderrel2}
\textstyle
\widetilde{c}\,\widetilde{U}+\sum\limits_{k=1}^{K}
\widetilde{h}_{k}(\dt,\bm{y},\bm{z})(\widetilde{b}_{k}\widetilde{U})=0
\;\;\text{ in }\calD'(\mR\!\times\! V'\!\times\! V'').
\end{equation}
Moreover, $\supp\widetilde{U}\subset\mR\times V'\times\{\bm{0}\}$,
$\widetilde{c}$ has no zeros on $V'\times V''$, and
$\widetilde{b}_{k}(\bm{y},\bm{0})=0$ for all $\bm{y}\in V'$ and all $k\in \{1,\cdots, K\}$.
For any open $W\subset V'\times V''$, we have that $U=0$ on $\mR\times\kappa^{-1}(W)$ if and only if $\widetilde{U}=0$
on $\mR\times W$.

Let $W'$ be a relatively compact open subset of $V'$ containing the
$\bm{y}$-coordinate of $\kappa(\bm{\xi}_{0})$.  Fix $A>0$, and set
$\Omega_{A}:=(-A,A)\!\times\! W'\!\times\! V''$. In the coordinates
$((t,\bm{y}),\bm{z})$, the submanifold $\mR\!\times\!\Sigma$ corresponds to
$(\mR\!\times \!V')\!\times\!\{\bm{0}\}$. Also, $(-A,A)\!\times\! W'$ is a relatively compact
open subset of $\mR\times V'$.
By Theorem~\ref{thm:structure}, every
$V\in\calD'(\mR\!\times \!V'\!\times\! V'')$ with
$\supp V\subset\mR\!\times \!V'\!\times\!\{\bm{0}\}$ can be written as
$$
\textstyle
V=\sum\limits_{|\bm{\alpha}|\le N}\partial_{\bm{z}}^{\bm{\alpha}}\delta_{\bm{0}}(\bm{z})
\otimes V_{\bm{\alpha}}\;\;\text{on }\Omega_{A},
\text{ where }V_{\bm{\alpha}}\in\calD'((-A,A)\times W'),
$$
for some integer $N\ge0$, and for a given $N$, the $V_{\bm{\alpha}}$ are
uniquely determined by $V$. We call the least such $N$ the
\emph{transversal order} $\mathrm{ord}\;\! V$ of $V$ on $\Omega_{A}$. In particular, $\mathrm{ord}\;\!0=0$.\footnote{We have
 $\mathrm{ord}(\dt V)\le\mathrm{ord}\;\!V$, and
$\mathrm{ord}(V_{1}+V_{2})\le\max\{\mathrm{ord}\;\!V_{1},\mathrm{ord}\;\!V_{2}\}$. }

For multi-indices $\bm{\beta},\bm{\alpha}$, we write $\bm{\beta}\!\le\!\bm{\alpha}$
if $\beta_{j}\!\le\!\alpha_{j}$ for all $j$, and in that case, we define
 $
\textstyle \binom{\bm{\alpha}}{\bm{\beta}}:=\frac{\bm{\alpha}!}{\bm{\beta}!\,(\bm{\alpha}-\bm{\beta})!}.
$
Let $g\in C^{\infty}(V'\!\times\! V'')$ be complex-valued, and for each multi-index $\bm{\gamma}$,
define $g_{\bm{\gamma}}(t,\bm{y})\!:=\!(\partial_{\bm{z}}^{\bm{\gamma}}g)(\bm{y},\bm{0})$
for all $(t,\bm{y})\!\in\!(-A,A)\!\times\! W'$.
For $V_{\bm{\alpha}}\in\calD'((-A,A)\!\times\! W')$, we have
\begin{equation}\label{eq:multdelta}
\textstyle
g(\partial_{\bm{z}}^{\bm{\alpha}}\delta_{\bm{0}}\otimes V_{\bm{\alpha}})
=\sum\limits_{\bm{\beta}\le\bm{\alpha}}\binom{\bm{\alpha}}{\bm{\beta}}
(-1)^{|\bm{\alpha}|-|\bm{\beta}|}
\partial_{\bm{z}}^{\bm{\beta}}\delta_{\bm{0}}\otimes
(g_{\bm{\alpha}-\bm{\beta}}V_{\bm{\alpha}})
\;\;\text{ on }\Omega_{A}.
\end{equation}
Indeed, for each test function $\Phi\in\calD(\Omega_{A})$, the left-hand side
of \eqref{eq:multdelta} maps $\Phi$ to
$\langle\partial_{\bm{z}}^{\bm{\alpha}}\delta_{\bm{0}}\otimes V_{\bm{\alpha}},g\Phi\rangle
=(-1)^{|\bm{\alpha}|}\langle V_{\bm{\alpha}},
(\partial_{\bm{z}}^{\bm{\alpha}}(g\Phi))(\cdot,\cdot,\bm{0})\rangle$, and
expanding $\partial_{\bm{z}}^{\bm{\alpha}}(g\Phi)$ using the Leibniz rule shows
that the right-hand side maps $\Phi$ to the same number.
Now let $V$ be as above with $\mathrm{ord}\;\!V\le N$. Then \eqref{eq:multdelta} implies:
\begin{itemize}
    \item[${\scaleobj{0.81}{\bullet}}$] If $N=0$, then
$gV=\delta_{\bm{0}}\otimes(g_{\bm{0}}V_{\bm{0}})$ on $\Omega_{A}$.

\smallskip

\noindent If $N\ge1$,
then
$\mathrm{ord}\pmb{(}gV-\sum\limits_{|\bm{\alpha}|=N}\partial_{\bm{z}}^{\bm{\alpha}}\delta_{\bm{0}}
\otimes(g_{\bm{0}}V_{\bm{\alpha}})\pmb{)}\le N-1$.

\noindent In particular, $\mathrm{ord}(gV)\le \mathrm{ord}\;\!V$.

\smallskip

    \item[${\scaleobj{0.81}{\bullet}}$] If $g$ vanishes on
$V'\times\{\bm{0}\}$, then $g_{\bm{0}}=0$.

\noindent So $gV=0$ if $N=0$, and
$\mathrm{ord}(gV)\le N-1$ if $N\ge1$.
\end{itemize}
As $\widetilde{h}_{k}(\dt,\bm{y},\bm{z})$ is composed of $\dt$ and
multiplications by smooth functions of $(\bm{y},\bm{z})$, it does not increase
the transversal order, and it maps $0$ to $0$.

We have $\widetilde{c}_{\bm{0}}(t,\bm{y})=\widetilde{c}(\bm{y},\bm{0})$
for $(t,\bm{y})\in(-A,A)\times W'$, and so $\widetilde{c}_{\bm{0}}$ is smooth (being
the composition of the smooth maps $\widetilde{c}$ and
$(t,\bm{y})\mapsto(\bm{y},\bm{0})$). Moreover, for $\bm{y}\in W'\subset V'$, as $\bm{0}\in V''$, we
have $(\bm{y},\bm{0})\in V'\!\times\! V''$. Since
$\widetilde{c}$ has no zeros on $V'\!\times\! V''$, it follows that
$\widetilde{c}_{\bm{0}}$ has no zeros on $(-A,A)\!\times \!W'$.

Let $N:=\mathrm{ord}\;\!\widetilde{U}$, and write
$$
\textstyle \widetilde{U}=\sum\limits_{|\bm{\alpha}|\le N}\partial_{\bm{z}}^{\bm{\alpha}}\delta_{\bm{0}}
\otimes\widetilde{U}_{\bm{\alpha}}\text{ on }\Omega_{A},\text{ where }\widetilde{U}_{\bm{\alpha}}\in\calD'((-A,A)\!\times\! W').
$$
We first show that $N=0$. Suppose that $N\ge1$. Then
$\mathrm{ord}(\widetilde{b}_{k}\widetilde{U})\le N-1$, and so
$\mathrm{ord}(\widetilde{h}_{k}(\dt,\bm{y},\bm{z})(\widetilde{b}_{k}\widetilde{U}))\le N-1$,
for each $k$. Moreover,
$$
\textstyle \mathrm{ord}\pmb{(}\widetilde{c}\,\widetilde{U}-\sum\limits_{|\bm{\alpha}|=N}
\partial_{\bm{z}}^{\bm{\alpha}}\delta_{\bm{0}}
\otimes(\widetilde{c}_{\bm{0}}\widetilde{U}_{\bm{\alpha}})\pmb{)}\le N-1.
$$
So \eqref{eq:orderrel2} gives
$$
\textstyle
\sum\limits_{|\bm{\alpha}|=N}\partial_{\bm{z}}^{\bm{\alpha}}\delta_{\bm{0}}
\otimes(\widetilde{c}_{\bm{0}}\widetilde{U}_{\bm{\alpha}})
+\sum\limits_{|\bm{\beta}|\le N-1}\partial_{\bm{z}}^{\bm{\beta}}\delta_{\bm{0}}
\otimes E_{\bm{\beta}}=0\;\;\text{ on }\Omega_{A}
$$
for some $E_{\bm{\beta}}\in\calD'((-A,A)\!\times \! W')$. By the uniqueness in Theorem~\ref{thm:structure},
we have $\widetilde{c}_{\bm{0}}\widetilde{U}_{\bm{\alpha}}=0$. Multiplying by
$1/\widetilde{c}_{\bm{0}}$,  we obtain $\widetilde{U}_{\bm{\alpha}}=0$ for all
$|\bm{\alpha}|=N$. So $\mathrm{ord}\;\!\widetilde{U}\le N-1$, a
contradiction. Thus $N=0$, i.e.,
$\widetilde{U}=\delta_{\bm{0}}\otimes\widetilde{U}_{\bm{0}}$ on $\Omega_{A}$.

Now each $\widetilde{b}_{k}\widetilde{U}=0$, giving
$\widetilde{h}_{k}(\dt,\bm{y},\bm{z})(\widetilde{b}_{k}\widetilde{U})=0$ on
$\Omega_{A}$ for each $k$. Moreover,
$\widetilde{c}\,\widetilde{U}=\delta_{\bm{0}}\otimes(\widetilde{c}_{\bm{0}}\widetilde{U}_{\bm{0}})$
on $\Omega_{A}$. So \eqref{eq:orderrel2} gives
$\delta_{\bm{0}}\otimes(\widetilde{c}_{\bm{0}}\widetilde{U}_{\bm{0}})=0$ on
$\Omega_{A}$. By the uniqueness in Theorem~\ref{thm:structure},
$\widetilde{c}_{\bm{0}}\widetilde{U}_{\bm{0}}=0$, and so
$\widetilde{U}_{\bm{0}}=0$. Hence $\widetilde{U}=0$ on $\Omega_{A}$.

As $A>0$ was arbitrary, $\widetilde{U}=0$ on $\mR\times W'\times V''$. Thus
$U=0$ on $\mR\times\Omega_{0}$, where $\Omega_{0}:=\kappa^{-1}(W'\times V'')$
is a neighbourhood of $\bm{\xi}_{0}$.
\end{proof}

\noindent  We now combine the previous two lemmas. The following result is
proved by induction on $\dimm Z$. For Theorem~\ref{thm:vanish}, only the case
$Z=\mR^{d}$ is needed. However, the inductive argument requires allowing arbitrary
closed semialgebraic sets $Z$.

\begin{proposition}\label{prop:descent}
Suppose that$\;\!:$
\begin{itemize}
    \item[${\scaleobj{0.81}{\bullet}}$] $\mfi$ is an ideal of $R,$ 
    \item[${\scaleobj{0.81}{\bullet}}$] 
$Z\subset\mR^{d}$ is a semialgebraic
set which is closed in $\mR^{d}$ (with respect to the Euclidean topology)$,$
such that $\calV(\mfi)\cap (\mC\times (iZ))=\emptyset,$
 \item[${\scaleobj{0.81}{\bullet}}$] $U\in\calD'(\mR_{t}\times\mR^{d}_{\bm{\xi}})$  is such that $\supp U\subset\mR\times Z,$ and 
 
 \noindent for all $p\in\mfi,$
 $p(\dt,i\bm{\xi})U=0$.
\end{itemize}
Then $U=0$.
\end{proposition}
\begin{proof}
We use induction on $\dimm Z$. If $Z=\emptyset$, then  there is nothing to prove.

Let $\dimm Z\ge  0$. Suppose that the result holds for closed semialgebraic sets of
smaller dimension.

Let $Y$ be the Zariski closure of $iZ$ in $\mC^{d}$. Denote the irreducible components of $Y$ by
$Y_{1},\cdots,Y_{m}$. Set
$Z_{j}:=\{\bm{\xi}\in Z\;|\;i\bm{\xi}\in Y_{j}\}$. For each $j$, let $W_{j}$ be the Zariski closure of $iZ_{j}$. Then
$W_{j}\subset Y_{j}$, as $Y_{j}$ is an affine variety containing $iZ_{j}$. Moreover,
$iZ=iZ_{1}\cup\cdots\cup iZ_{m}\subset W_{1}\cup\cdots\cup W_{m}$. Since the
right-hand side is an affine variety, it contains the Zariski closure $Y$ of
$iZ$. Now fix $j$. Then $Y_{j}\subset W_{1}\cup\cdots\cup W_{m}$, and so
$Y_{j}=(Y_{j}\cap W_{1})\cup\cdots\cup(Y_{j}\cap W_{m})$. As $Y_{j}$ is
irreducible, $Y_{j}\subset W_{l}$ for some $l$, and so $Y_{j}\subset W_{l}\subset Y_{l}$.
Since $Y_{j}\not\subset Y_{l}$ for $l\ne j$, we get $l=j$, and hence
$W_{j}=Y_{j}$. Thus $iZ_{j}$ is Zariski dense in $Y_{j}$ for each $j$.

Applying Lemma~\ref{lem:generic} to $Y_{j}$, $Z_{j}$ and $\mfi$, we get
$p_{j}\in\mfi$ and $c_{j}\in\mC[X_{1},\cdots,X_{d}]$ such that
$c_{j}\notin\calI(Y_{j})$, and
\begin{equation}\label{eq:pj}
\textstyle
p_{j}=c_{j}+\sum\limits_{l=1}^{L_j} h_{jl}b_{jl}\;\;\text{ for some } h_{jl}\in R\text{ and }
b_{jl}\in\calI(Y_{j}).
\end{equation}
Here $\calI(Y_{j})=\{q\in \mC[X_1,\cdots, X_d]\;|\;q(\bm{\lambda})=0\text{ for all }\bm{\lambda}\in Y_j\}$.

We call a point $\bm{\xi}\in Z$ \emph{admissible} if

\vspace{0.06cm}

\noindent (a) $Z$ coincides with a $C^{\infty}$ submanifold of $\mR^{d}$ in some
neighbourhood of $\bm{\xi}$,

\vspace{0.06cm}

\noindent (b) $i\bm{\xi}$ belongs to exactly one of the components $Y_{j}$, and

\vspace{0.06cm}

\noindent (c) $c_{j}(i\bm{\xi})\ne0$ for that $j$.

\vspace{0.06cm}

\noindent
Let $G$ denote the set of admissible points. Let $B\subset Z$ be as in
Theorem~\ref{thm:strat} applied to $A=Z$.
Set
$$
\textstyle
F_{(b)}\!:=\!\bigcup\limits_{1\le j<j'\le m}\!\{\bm{\xi}\in Z\;|\;i\bm{\xi}\in Y_{j}\cap Y_{j'}\} \text{ and }
F_{(c)}\!:=\!\bigcup\limits_{1\le j\le m}\!\{\bm{\xi}\in Z_{j}\;|\;c_{j}(i\bm{\xi})=0\}.
$$
Let
$Z':=\ol{B\cup F_{(b)}\cup F_{(c)}}$  be the closure of $B\cup F_{(b)}\cup F_{(c)}$ in $\mR^{d}$ with respect
to the Euclidean topology in $\mR^d$.
Then $Z\setminus G\subset B\cup F_{(b)}\cup F_{(c)}\subset Z'$,
since every point of $Z\setminus(B\cup F_{(b)}\cup F_{(c)})$ satisfies {\upshape(a)},
{\upshape(b)} and {\upshape(c)}.
Moreover, $Z'$ is a semialgebraic subset of $Z$. Indeed, $B$ is
semialgebraic by Theorem~\ref{thm:strat}. The sets $F_{(b)}$ and $F_{(c)}$ are
semialgebraic (as they are defined within $Z$ by the real and imaginary
parts of polynomial equations). So $B\cup F_{(b)}\cup F_{(c)}$ is semialgebraic,
and by Theorem~\ref{thm:dims}(2), so is its closure $Z'$. Finally,
$Z'\subset Z$, since $B\cup F_{(b)}\cup F_{(c)}\subset Z$ and $Z$ is closed in $\mR^d$.

\smallskip

\noindent {\bf Step 1.} We claim that  $\dimm Z'<\dimm Z$.

\vspace{0.06cm}

\noindent 
The points of $Z$ that do not satisfy (a) belong to $B$, which has dimension smaller than $\dimm Z$ by Theorem~\ref{thm:strat}.
  
\vspace{0.06cm}

\noindent The points of $Z$ that do not satisfy (b) belong to
$$
\textstyle F_{(b)}=\bigcup\limits_{1\le j<j'\le m}S_{jj'},
\text{ where }S_{jj'}:=\{\bm{\xi}\in Z\;|\;i\bm{\xi}\in Y_{j}\cap Y_{j'}\}.
$$ 
Fix $1\!\le\! j\!<\!j'\!\le\! m$. As $\bm{\xi}\mapsto i\bm{\xi}$ is a linear
automorphism of $\mC^{d}$, the Zariski closures of $S_{jj'}$ and of $iS_{jj'}$
have the same dimension. Similarly, the Zariski closures of $Z_{j}$ and of
$iZ_{j}$ have the same dimension.
Since $iS_{jj'}\subset Y_{j}\cap Y_{j'}$ and $Y_{j}\cap Y_{j'}$ is an affine
variety, the Zariski closure of $iS_{jj'}$ is contained in
$Y_{j}\cap Y_{j'}$. Moreover, $Y_{j}\cap Y_{j'}$ is a proper subvariety of the
irreducible variety $Y_{j}$, as $Y_{j}\not\subset Y_{j'}$. The
Zariski closure of $iZ_{j}$ is $Y_{j}$, as shown earlier. So
 $
\textstyle
\dimm S_{jj'}\!\le\!\dimm(Y_{j}\cap Y_{j'})\!<\!\dimm Y_{j}\!=\!\dimm Z_{j}\!\le\!\dimm Z 
$ 
 by Theorem~\ref{thm:dims}(1),(3).

\vspace{0.06cm}
   
\noindent  The points of $Z$ that satisfy (b) but not (c) belong to
$$
\textstyle F_{(c)}={\scaleobj{0.96}{\bigcup\limits_{1\le j\le m}}}T_{j},
\text{ where }T_{j}:=\{\bm{\xi}\in Z_{j}\;|\;c_{j}(i\bm{\xi})=0\}.
$$
Fix $1\!\le\! j\!\le\! m$. The Zariski closures of $T_{j}$ and of
$iT_{j}$ have the same dimension.
Since $iT_{j}\subset Y_{j}\cap\calV(c_{j})$ and $Y_{j}\cap\calV(c_{j})$ is an
affine variety, the Zariski closure of $iT_{j}$ is contained in
$Y_{j}\cap\calV(c_{j})$. Moreover, $Y_{j}\cap\calV(c_{j})$ is a proper
subvariety of the irreducible variety $Y_{j}$, as $c_{j}\notin\calI(Y_{j})$
means that $c_{j}$ does not vanish at some point of $Y_{j}$. So
 $
\textstyle
\dimm T_{j}\!\le\!\dimm(Y_{j}\cap\calV(c_{j}))\!<\!\dimm Y_{j}\!=\!\dimm Z_{j}\!\le\!\dimm Z
$
 by Theorem~\ref{thm:dims}(1),(3).

Consequently, $\dimm(B\cup F_{(b)}\cup F_{(c)})<\dimm Z$ by
Theorem~\ref{thm:dims}(3), and so $\dimm Z'<\dimm Z$ by
Theorem~\ref{thm:dims}(2).

\smallskip

\noindent {\bf Step 2.} We will show that  $U$ vanishes in a neighbourhood of $\mR\times G$. Let $\bm{\xi}_{0}\in G$, and let $j$ be the unique index such that
$i\bm{\xi}_{0}\in Y_{j}$ (see (b)). Thus, 
$i\bm{\xi}_{0}\notin Y_{j'}$ for all $j'\ne j$. Each $Y_{j'}$ (being the common zero set of a family of polynomials) is closed in
$\mC^{d}$ (with respect to the Euclidean
topology). Then, in light of (a), there exists a sufficiently small open ball $\Omega$
centred at $\bm{\xi}_{0}$ such that $\Sigma:=Z\cap\Omega$ is a $C^{\infty}$
submanifold of $\Omega$ of some dimension $m_\Sigma$, which is closed in $\Omega$
since $Z$ is closed, and such that $i\Omega\cap Y_{j'}=\emptyset$ for all
$j'\ne j$. In
particular, $i\Sigma\subset iZ\cap i\Omega\subset Y\cap i\Omega\subset Y_{j}$.
Then each function
$\bm{\xi}\mapsto b_{jl}(i\bm{\xi})$ vanishes on $\Sigma$ (as
$b_{jl}\in\calI(Y_{j})$). Since the polynomials $b_{jl}$ do not involve $T$, we have
$((h_{jl}b_{jl})(\dt,i\bm{\xi}))U=h_{jl}(\dt,i\bm{\xi})(b_{jl}(i\bm{\xi})U)$.
So applying \eqref{eq:pj} to $U$, and using  $p_{j}(\dt,i\bm{\xi})U=0$, we obtain 
$$
\textstyle
c_{j}(i\bm{\xi})\,U+{\scaleobj{0.96}{\sum\limits_{l=1}^{L_{j}}}}h_{jl}(\dt,i\bm{\xi})
(b_{jl}(i\bm{\xi})U)=0
\;\;\text{ on }\mR\times\Omega .
$$
Moreover, $\supp U\cap(\mR\times\Omega)\subset\mR\times\Sigma$. So, by
Lemma~\ref{lem:jets} applied to $U|_{\mR\times\Omega}$, with the
complex-valued smooth functions $\bm{\xi}\mapsto c_{j}(i\bm{\xi})$ and
$\bm{\xi}\mapsto b_{jl}(i\bm{\xi})$, and the operators $h_{jl}(\dt,i\bm{\xi})$,
we conclude that  $U=0$ on $\mR\times\Omega_{0}$, where
$\Omega_{0}:=\{\bm{\xi}\in\Omega\;|\;c_{j}(i\bm{\xi})\ne0\}$. The set
$\Omega_{0}$ is open (as $c_{j}$ is continuous), and it contains
$\bm{\xi}_{0}$ by (c). Thus $\mR\times\Omega_{0}$ is a neighbourhood of
$\mR\times\{\bm{\xi}_{0}\}$.

\smallskip 

\noindent {\bf Step 3.} By Step 2, $U$ vanishes on a neighbourhood of
$\mR\times G$. Because  $\supp U\subset\mR\times Z$, it follows that
$\supp U\subset\mR\times(Z\setminus G)\subset\mR\times Z'$. Moreover, $Z'$ is
a closed semialgebraic subset of $Z$, and so the assumption on $\mfi$ also
holds with $Z'$ in place of $Z$, since
$\calV(\mfi)\cap(\mC\times iZ')\subset\calV(\mfi)\cap(\mC\times iZ)=\emptyset$.
As $\dimm Z'<\dimm Z$ by Step 1, the induction hypothesis gives $U=0$.
\end{proof}

\begin{spacing}{1.1}
\begin{proof}[Proof of Theorem~\ref{thm:vanish}]
Let $u\in S$ satisfy $p(\dt,\dbx)u=0$ for all $p\in\mfi$. 
Then 
 $
\textstyle p(\dt,i\bm{\xi})\widehat{u}=\widehat{p(\dt,\dbx)u}=0$ for all $p\in\mfi.
$ 
Let $U:=K_{u}\in\calD'(\mR_{t}\times\mR^{d}_{\bm{\xi}})$ be as in
Lemma~\ref{lem:kernel}. By Lemma~\ref{lem:kernel}(2), we obtain 
 $ 
\textstyle p(\dt,i\bm{\xi})U=0$ for all $p\in\mfi.
$ 
We apply Proposition~\ref{prop:descent} with $Z\!=\!\mR^{d}$. This set is closed in $\mR^d$ (with the Euclidean topology) and
semialgebraic. Also,  $\supp U\subset\mR\times Z$ holds trivially. As $iZ=(i\mR)^{d}$, we have $\mC\times iZ=\Lambda$. So
$\calV(\mfi)\cap(\mC\times iZ)=\calV(\mfi)\cap\Lambda=\emptyset$. 
Proposition~\ref{prop:descent} implies $U=0$. Consequently, $u=0$ by Lemma~\ref{lem:kernel}(3).
\end{proof}
\end{spacing}

\goodbreak

\section{Construction of solutions}\label{sec:construct}

\noindent In this section, we will prove the remaining half of Theorem~\ref{thm:A}: whenever
$\calV(M\!:\!r)\cap\Lambda\ne\emptyset$, we have $r\notin\cl_{S}(M)$ (i.e.,
there exists a $u\in\B_{S}(M)$ such that $r(\dt,\dbx)u\neq 0$). 
The entries of such a $u$ will be polynomial multiples
 of an exponential $e^{\sigma t+\bm{\lambda}\cdot\bm{x}}$
with $\bm{\lambda}\in(i\mR)^{d}$. The
construction uses finite-dimensional linear algebra and Krull's intersection
theorem.

Fix $(\sigma,\bm{\lambda})\in\mC^{1+d}$. Recall that 
$$
\textstyle 
e_{(\sigma,\bm{\lambda})}(t,\bm{x}):=
e^{\sigma t+\bm{\lambda}\cdot\bm{x}}\text{ for all }(t,\bm{x})\in \mR^{1+d}.
$$  
For $k\in\mN$, define the finite-dimensional complex vector space 
$$
\textstyle
E^{(k)}:=\{qe_{(\sigma,\bm{\lambda})}\;|\;q\in\mC[t,\bm{x}],\ \deg q\!<\!k\}.
$$
Here $\deg$ denotes the total degree (see, e.g., \cite[Ch.~1, \S1, Def.~3]{CLO}).
Recall also that 
$$
\textstyle 
\mfm_{(\sigma,\bm{\lambda})}:=\langle T-\sigma, X_{1}-\lambda_{1},\cdots,
X_{d}-\lambda_{d}\rangle.
$$
Then $E^{(k)}$ has the same dimension as
$R/\mfm_{(\sigma,\bm{\lambda})}^{k}$ (see Lemma~\ref{lem:pairing} below).  

\begin{lemma}\label{lem:shift}
 Let $(\sigma,\bm{\lambda})\in\mC^{1+d}$. 
 For $p\in R,$ define $\widetilde{p}$ by 
 $$
 \textstyle \widetilde{p}(T,\bm{X}):=p(T+\sigma,\bm{X}+\bm{\lambda}).
 $$
 \noindent 
  Then for all
$p\in R$ and all $q\in\mC[t,\bm{x}],$
\begin{equation}
\label{eq:shift}
\textstyle
p(\dt,\dbx)(qe_{(\sigma,\bm{\lambda})})
=(\widetilde{p}(\dt,\dbx)q)e_{(\sigma,\bm{\lambda})}.
\end{equation}
\end{lemma}

\begin{proof}
By the Leibniz rule, and as
$\dt e_{(\sigma,\bm{\lambda})}=\sigma e_{(\sigma,\bm{\lambda})}$ and
$\partial_{x_{j}}e_{(\sigma,\bm{\lambda})}=\lambda_{j}e_{(\sigma,\bm{\lambda})}$,
$$
\textstyle
\begin{array}{rcl}
\dt(qe_{(\sigma,\bm{\lambda})})\!\!\!&=&\!\!\!\pmb{(}(\dt+\sigma)q\pmb{)}e_{(\sigma,\bm{\lambda})},\\[0.1cm]
\partial_{x_{j}}(qe_{(\sigma,\bm{\lambda})})\!\!\!&=&\!\!\!\pmb{(}(\partial_{x_{j}}+\lambda_{j})q\pmb{)}e_{(\sigma,\bm{\lambda})}
\;\;(1\!\le\! j\!\le\! d).
\end{array}
$$
Since $(\dt+\sigma)q$ and $(\partial_{x_{j}}+\lambda_{j})q$ are again
polynomials, these identities can be iterated. So, for every multi-index
$\bm{\gamma}=(\gamma_{0},\gamma_{1},\cdots,\gamma_{d})$,
$$
\textstyle
\dt^{\gamma_{0}}\partial_{x_{1}}^{\gamma_{1}}\cdots\partial_{x_{d}}^{\gamma_{d}}
(qe_{(\sigma,\bm{\lambda})})
=\pmb{(}(\dt+\sigma)^{\gamma_{0}}(\partial_{x_{1}}+\lambda_{1})^{\gamma_{1}}\cdots
(\partial_{x_{d}}+\lambda_{d})^{\gamma_{d}}q\pmb{)}e_{(\sigma,\bm{\lambda})}.
$$
If $p:=T^{\gamma_{0}}X_{1}^{\gamma_{1}}\cdots X_{d}^{\gamma_{d}}$, then 
the left-hand side is $p(\dt,\dbx)(qe_{(\sigma,\bm{\lambda})})$. Moreover, we have 
$\widetilde{p}=(T+\sigma)^{\gamma_{0}}(X_{1}+\lambda_{1})^{\gamma_{1}}\cdots
(X_{d}+\lambda_{d})^{\gamma_{d}}$,  and so the operator on the right-hand side is
$\widetilde{p}(\dt,\dbx)$. 
Thus \eqref{eq:shift} holds for monomials $p$, and
so also for all $p\in R$ by linearity.
\end{proof}

\noindent In particular, as the action of $\widetilde{p}(\dt,\dbx)$ on polynomials $q$ does not increase the
degree of $q$, $E^{(k)}$ is invariant under the action of $p(\dt,\dbx)$ for all $p\in R$.

 \goodbreak 

\noindent Define $\langle\cdot,\cdot\rangle:R\times E^{(k)}\to\mC$ by 
$$
\textstyle
\langle p,v\rangle:=(p(\dt,\dbx)v)(0,\bm{0})\text{ for all }p\in R \text{  and  all } v\in E^{(k)}.
$$

\begin{lemma}\label{lem:pairing}
Let $(\sigma,\bm{\lambda})\in\mC^{1+d}$ and $k\in\mN$. Then$\;\!:$
\begin{enumerate}
\item[{\em (1)}] $\langle p,v\rangle=0$ for all
$p\in\mfm_{(\sigma,\bm{\lambda})}^{k}$ and all $v\in E^{(k)}$. 

\noindent So 
$\langle p+\mfm_{(\sigma,\bm{\lambda})}^{k},v\rangle:=\langle p,v\rangle$ is
well-defined for $p\in R$ and $v\in E^{(k)}$.
\item[{\em (2)}] Let $(R/\mfm_{(\sigma,\bm{\lambda})}^{k})^{*}$ denote the dual space of $R/\mfm_{(\sigma,\bm{\lambda})}^{k}$.

\noindent 
Then 
 $
\textstyle
E^{(k)}\owns v\mapsto\langle\cdot,v\rangle\in
(R/\mfm_{(\sigma,\bm{\lambda})}^{k})^{*}
$ 
is a vector space isomorphism.
 That is$,$ for every linear
 functional $\ell$ on $R/\mfm_{(\sigma,\bm{\lambda})}^{k},$ there exists a unique 
 $v\in E^{(k)}$ such that $\ell(p+\mfm_{(\sigma,\bm{\lambda})}^{k})=\langle p,v\rangle$
 for all $p\in R$.
\item[{\em (3)}] Let $v\in E^{(k)}$. Then  $v=0$ if and only if
$\langle a,v\rangle=0$ for all $a\in R$.

\smallskip

\item[{\em (4)}] $\langle ap,v\rangle=\langle a,p(\dt,\dbx)v\rangle$ for all
$a,p\in R$ and all $v\in E^{(k)}$.
\end{enumerate}
\end{lemma}
\begin{proof}
Let
$P_{k}\!:=\!\{q\in\mC[t,\bm{x}]\;|\;\deg q\!<\!k\}$. The map
$P_{k}\owns q\mapsto qe_{(\sigma,\bm{\lambda})}\in E^{(k)}$ is a vector space
isomorphism. 
In particular, the functions  
$\bm{z}^{\bm{\beta}}e_{(\sigma,\bm{\lambda})}$ (see below) with $|\bm{\beta}|<k$ 
form a basis of $E^{(k)}$. For a multi-index
$\bm{\gamma}\!=\!(\gamma_{0},\gamma_{1},\cdots,\gamma_{d})$, define 
$$
\textstyle
\begin{array}{rcl}
\bm{z}^{\bm{\gamma}}\!\!\!&:=&\!\!\!t^{\gamma_{0}}x_{1}^{\gamma_{1}}\cdots x_{d}^{\gamma_{d}}
\in\mC[t,\bm{x}],\\[0.1cm]
\bm{Z}^{\bm{\gamma}}\!\!\!&:=&\!\!\!T^{\gamma_{0}}X_{1}^{\gamma_{1}}\cdots X_{d}^{\gamma_{d}}\in R,
\\[0.03cm]
\bm{Z}_{(\sigma,\bm{\lambda})}^{\bm{\gamma}}\!\!\!&:=&\!\!\!(T-\sigma)^{\gamma_{0}}
(X_{1}-\lambda_{1})^{\gamma_{1}}\cdots(X_{d}-\lambda_{d})^{\gamma_{d}}\in R, \text{ and}\\[0.1cm]
\partial^{\bm{\gamma}}\!\!\!&:=&\!\!\!\bm{Z}^{\bm{\gamma}}(\dt,\dbx)
=\dt^{\gamma_{0}}\partial_{x_{1}}^{\gamma_{1}}\cdots\partial_{x_{d}}^{\gamma_{d}}.
\end{array}
$$
\begin{spacing}{1.2}
\noindent The substitution $p\mapsto\widetilde{p}$ in \eqref{eq:shift}, that is,
$\widetilde{p}(T,\bm{X})=p(T+\sigma,\bm{X}+\bm{\lambda})$, is a linear
bijection of $R$ onto itself, with inverse
$p\mapsto p(T-\sigma,\bm{X}-\bm{\lambda})$. It maps
$\bm{Z}_{(\sigma,\bm{\lambda})}^{\bm{\gamma}}$ to $\bm{Z}^{\bm{\gamma}}$ for every multi-index
 $\bm{\gamma}$. As the monomials $\bm{Z}^{\bm{\gamma}}$ form a basis of $R$, so do the
$\bm{Z}_{(\sigma,\bm{\lambda})}^{\bm{\gamma}}$. Since $\mfm_{(\sigma,\bm{\lambda})}$ is generated by
$T-\sigma,X_{1}-\lambda_{1},\cdots,X_{d}-\lambda_{d}$, the ideal
$\mfm_{(\sigma,\bm{\lambda})}^{k}$, considered as a vector space, is spanned by the
$\bm{Z}_{(\sigma,\bm{\lambda})}^{\bm{\gamma}}$ with $|\bm{\gamma}|\ge k$. Thus the residue classes
$\bm{Z}_{(\sigma,\bm{\lambda})}^{\bm{\gamma}}+\mfm_{(\sigma,\bm{\lambda})}^{k}$ in
$R/\mfm_{(\sigma,\bm{\lambda})}^{k}$, with $|\bm{\gamma}|<k$, form a basis of the complex vector space
$R/\mfm_{(\sigma,\bm{\lambda})}^{k}$.
\end{spacing}

Let $\bm{\gamma},\bm{\beta}$ be multi-indices. Since
$\widetilde{\bm{Z}_{(\sigma,\bm{\lambda})}^{\bm{\gamma}}}=\bm{Z}^{\bm{\gamma}}$,
we obtain
$$
\textstyle
\begin{array}{rcl}
\langle \bm{Z}_{(\sigma,\bm{\lambda})}^{\bm{\gamma}},\bm{z}^{\bm{\beta}}e_{(\sigma,\bm{\lambda})}\rangle
\!\!\!&=&\!\!\!\pmb{(}\bm{Z}_{(\sigma,\bm{\lambda})}^{\bm{\gamma}}(\dt,\dbx)(\bm{z}^{\bm{\beta}}e_{(\sigma,\bm{\lambda})})\pmb{)}(0,\bm{0})
=\pmb{(}(\partial^{\bm{\gamma}}\bm{z}^{\bm{\beta}})e_{(\sigma,\bm{\lambda})}\pmb{)}(0,\bm{0})\\[0.1cm]
\!\!\!&=&\!\!\!(\partial^{\bm{\gamma}}\bm{z}^{\bm{\beta}})(0,\bm{0})\cdot e_{(\sigma,\bm{\lambda})}(0,\bm{0})
=(\partial^{\bm{\gamma}}\bm{z}^{\bm{\beta}})(0,\bm{0})\cdot 1
\\[0.1cm]
\!\!\!&=&\!\!\!(\partial^{\bm{\gamma}}\bm{z}^{\bm{\beta}})(0,\bm{0}).
\end{array}
$$
Moreover,
\begin{equation}\label{eq:diagpair}
\textstyle
(\partial^{\bm{\gamma}}\bm{z}^{\bm{\beta}})(0,\bm{0})
=\left\{\!\!\begin{array}{ll}
\bm{\gamma}!&\!\!\textrm{if }\bm{\gamma}=\bm{\beta},\\
0&\!\!\textrm{otherwise.}
\end{array}\right.
\end{equation}
For the case $\bm{\gamma}\neq \bm{\beta}$, we note that
$\partial^{\bm{\gamma}}\bm{z}^{\bm{\beta}}\!\equiv\!0$ if $\gamma_{j}\!>\!\beta_{j}$ for some $j$, and
 is otherwise a nonconstant monomial, which vanishes at the origin.

\goodbreak

\noindent (1) The ideal $\mfm_{(\sigma,\bm{\lambda})}^{k}$, considered as a vector space, is spanned
by the $\bm{Z}_{(\sigma,\bm{\lambda})}^{\bm{\gamma}}$ with $|\bm{\gamma}|\ge k$, and $E^{(k)}$
is spanned by the $\bm{z}^{\bm{\beta}}e_{(\sigma,\bm{\lambda})}$ with $|\bm{\beta}|<k$. For
such $\bm{\gamma}$ and $\bm{\beta}$, we have $\bm{\gamma}\ne\bm{\beta}$, and so
$\langle \bm{Z}_{(\sigma,\bm{\lambda})}^{\bm{\gamma}},\bm{z}^{\bm{\beta}}e_{(\sigma,\bm{\lambda})}\rangle=0$ by
\eqref{eq:diagpair}. The claim now follows using bilinearity.

\medskip

\noindent (2) Let $\ell$ be a linear functional on
$R/\mfm_{(\sigma,\bm{\lambda})}^{k}$, and set
$$
\textstyle
v:=\sum\limits_{|\bm{\beta}|<k}\frac{1}{\bm{\beta}!} \ell(\bm{Z}_{(\sigma,\bm{\lambda})}^{\bm{\beta}}+\mfm_{(\sigma,\bm{\lambda})}^{k}) \bm{z}^{\bm{\beta}}e_{(\sigma,\bm{\lambda})}\in E^{(k)}.
$$
By \eqref{eq:diagpair},
$$
\textstyle \langle \bm{Z}_{(\sigma,\bm{\lambda})}^{\bm{\gamma}},v\rangle=\ell(\bm{Z}_{(\sigma,\bm{\lambda})}^{\bm{\gamma}}+\mfm_{(\sigma,\bm{\lambda})}^{k})
\text{ for all }|\bm{\gamma}|<k.
$$
As the residue classes of such $\bm{Z}_{(\sigma,\bm{\lambda})}^{\bm{\gamma}}$ form
a basis of $R/\mfm_{(\sigma,\bm{\lambda})}^{k}$, we get by linearity that
$\ell(p+\mfm_{(\sigma,\bm{\lambda})}^{k})\!=\!\langle p,v\rangle$ for all $p\in R$.
This shows the existence part.

\medskip

 To show uniqueness, suppose
$$
\textstyle v=\sum\limits_{|\bm{\beta}|<k}c_{\bm{\beta}}\bm{z}^{\bm{\beta}}e_{(\sigma,\bm{\lambda})}\in E^{(k)}
$$
satisfies $\langle p,v\rangle=0$ for all $p\in R$. For $\widetilde{\bm{\beta}}$ satisfying
$|\widetilde{\bm{\beta}}|<k$, we get using \eqref{eq:diagpair} that
$0=\langle \bm{Z}_{(\sigma,\bm{\lambda})}^{\widetilde{\bm{\beta}}},v\rangle
=\widetilde{\bm{\beta}}!\, c_{\widetilde{\bm{\beta}}}$, and so
$c_{\widetilde{\bm{\beta}}}=0$. Consequently, $v=0$.

\medskip

\noindent (3) If $v=0$, then clearly $\langle a,v\rangle=0$ for all $a\in R$.

\noindent Conversely, if  $\langle a,v\rangle=0$ for all $a\in R$, then $v=0$ by the
uniqueness in (2).

\medskip

\noindent (4) By the invariance of $E^{(k)}$ under $p(\dt,\dbx)$,
$p(\dt,\dbx)v\in E^{(k)}$ and
\[
\textstyle
\begin{array}{rcl}
\langle ap,v\rangle\!\!\!&=&\!\!\!\pmb{(}((ap)(\dt,\dbx))v\pmb{)}(0,\bm{0})
\\[0.1cm]
\!\!\!&=&\!\!\!\pmb{(}a(\dt,\dbx)p(\dt,\dbx)v\pmb{)}(0,\bm{0})
=\langle a,p(\dt,\dbx)v\rangle.
\end{array}\qedhere
\]
\end{proof}

\noindent We extend the pairing above to vectors as follows. For $r=(r_{1},\cdots,r_{n})\in R^{n}$ and
$u=(u_{1},\cdots,u_{n})\in(E^{(k)})^{n}$, we set
$$
\textstyle
\langle r,u\rangle:=(r(\dt,\dbx)u)(0,\bm{0})
=\sum\limits_{j=1}^{n}\langle r_{j},u_{j}\rangle.
$$
Applying Lemma~\ref{lem:pairing} to each component, we obtain:
\begin{itemize}
    \item[(V1)] $\langle r,u\rangle$ depends only on
the class
$$
\textstyle \pi(r):=(r_{1}+\mfm_{(\sigma,\bm{\lambda})}^{k},\cdots,r_{n}+\mfm_{(\sigma,\bm{\lambda})}^{k})
$$
of $r$ in $(R/\mfm_{(\sigma,\bm{\lambda})}^{k})^{n}$. Indeed, if $r'\in R^{n}$ satisfies $\pi(r)=\pi(r')$, then $r_{j}-r_{j}'\in\mfm_{(\sigma,\bm{\lambda})}^{k}$
for each $j$. By Lemma~\ref{lem:pairing}(1),
$$
\textstyle \langle r,u\rangle-\langle r',u\rangle
=\sum\limits_{j=1}^{n}\langle r_{j}-r_{j}',u_{j}\rangle=0.
$$
\begin{spacing}{1.1}
\item[(V2)] For each
linear functional $\ell$ on $(R/\mfm_{(\sigma,\bm{\lambda})}^{k})^{n}$, there
exists a unique $u\in(E^{(k)})^{n}$ such that
$\ell(\pi(r))\!=\!\langle r,u\rangle$ for all $r\in R^{n}$. 
 Indeed, given $\ell$,
let $\ell_{j}$ be the linear functional on $R/\mfm_{(\sigma,\bm{\lambda})}^{k}$
obtained by restricting $\ell$ to the $j^{\text{th}}$ factor, and let $u_{j}\in E^{(k)}$
correspond to $\ell_{j}$ as in Lemma~\ref{lem:pairing}(2). Then
 $$
\textstyle 
\ell(\pi(r))=\sum\limits_{j=1}^n\ell_{j}(r_{j}+\mfm_{(\sigma,\bm{\lambda})}^{k})
=\sum\limits_{j=1}^n\langle r_{j},u_{j}\rangle=\langle r,u\rangle.
$$
\noindent 
For uniqueness, by linearity in the $u$-slot, it suffices to show that if
$\langle r,u\rangle=0$ for all $r\in R^{n}$, then $u=0$. Taking
$r=(0,\cdots,0,p,0,\cdots,0)$, with $p\in R$ in the $j^{\text{th}}$ place, we
obtain $\langle p,u_{j}\rangle=0$ for all $p\in R$, and so $u_{j}=0$ by
Lemma~\ref{lem:pairing}(3), for each $j$.

\vspace{0.1cm}

    \item[(V3)] $\langle ar,u\rangle
=\langle a,r(\dt,\dbx)u\rangle$ for all $a\in R$, $r\in R^{n}$ and
$u\in(E^{(k)})^{n}$. 

\noindent Indeed, by Lemma~\ref{lem:pairing}(4),
$$
\textstyle 
\begin{array}{rcl}
\langle ar,u\rangle\!\!\!&=&\!\!\! 
\sum\limits_{j=1}^{n}\langle ar_{j},u_{j}\rangle
=\sum\limits_{j=1}^{n}\langle a,r_{j}(\dt,\dbx)u_{j}\rangle
\\
\!\!\!&=&\!\!\!\langle a, \sum\limits_{j=1}^{n}r_{j}(\dt,\dbx)u_{j}\rangle
=\langle a,r(\dt,\dbx)u\rangle.
\end{array}
$$
\end{spacing}
\end{itemize}

\vspace{-0.9cm}

\begin{lemma}\label{lem:dualsolve}
$\;$

\noindent 
Let $(\sigma,\bm{\lambda})\in\mC^{1+d},$ $k\in\mN,$ $M$ be a submodule of $R^{n},$ and
$u\in(E^{(k)})^{n}$. Then$\;\!:$
\begin{enumerate}
\item[{\em (1)}] $r(\dt,\dbx)u=0$ for all $r\in M$ if and only if
$\langle r,u\rangle=0$ for all $r\in M$.
\item[{\em (2)}] For $r\in R^{n},$ we have $r(\dt,\dbx)u=0$ if and only if
$\langle ar,u\rangle=0$ for all $a\in R$.
\end{enumerate}
\end{lemma}

\begin{proof} We prove (2) first. Let $r\in R^{n}$. Since $E^{(k)}$ is
invariant under $p(\dt,\dbx)$ for all $p\in R$, and because 
$$
\textstyle r(\dt,\dbx)u=\sum\limits_{j=1}^{n}r_{j}(\dt,\dbx)u_{j},
$$
we have $r(\dt,\dbx)u\in E^{(k)}$. By Lemma~\ref{lem:pairing}(3),
$r(\dt,\dbx)u=0$ if and only if $\langle a,r(\dt,\dbx)u\rangle\!=\!0$ for all
$a\!\in\! R$. As $\langle a,r(\dt,\dbx)u\rangle\!=\!\langle ar,u\rangle$ by (V3), (2) holds.

\medskip 

\noindent 
(1) If $r(\dt,\dbx)u=0$ for all $r\in M$, then for each $r\in M$,
$$
\textstyle \langle r,u\rangle=(r(\dt,\dbx)u)(0,\bm{0})=0.
$$
Conversely, suppose that
$\langle r,u\rangle=0$ for all $r\in M$. Let $\widetilde{r}\in M$. Since $M$ is a submodule, $a\widetilde{r}\in M$ for all $a\in R$, 
and so $\langle a\widetilde{r},u\rangle=0$.
By (2), $\widetilde{r}(\dt,\dbx)u=0$. As $\widetilde{r}\in M$ was arbitrary, the claim follows.
\end{proof}

\noindent By Lemma~\ref{lem:exp}, $E^{(k)}\subset S$ if and only if
$(\sigma,\bm{\lambda})\in\Lambda$. In the following theorem, Krull's
intersection theorem provides a $k$ for which (V2) yields a
$u\in(E^{(k)})^{n}$, and Lemma~\ref{lem:dualsolve} shows that $u$ satisfies
the equations given by $M$, but not the one given by $r$. If
$(\sigma,\bm{\lambda})\in\Lambda$, then $u\in S^{n}$ by Lemma~\ref{lem:exp}.

\begin{theorem}\label{thm:construct} 
Let $M$ be a submodule of $R^{n},$ $r\!\in \!R^{n},$ and 
$(\sigma,\bm{\lambda})\!\in\!\calV(M\!:\!r)\cap\Lambda$. 
Then there exist $k\in\mN$
and $u\in\B_{S}(M)\cap(E^{(k)})^{n}$ such that $r(\dt,\dbx)u\ne0$. In
particular$,$ $r\notin\cl_{S}(M)$.
\end{theorem}

\begin{spacing}{1.2}
\begin{proof} We claim that $r\notin M+\mfm_{(\sigma,\bm{\lambda})}^{k}R^{n}$ for some $k\in\mN$.  
Suppose on the contrary that for all $k\in \mN$, we have $r\in M+\mfm_{(\sigma,\bm{\lambda})}^{k}R^{n}$. 
The $R$-module $Q:=R^{n}/M$ is finitely generated. Let $\ol{r}:=r+M\in Q$. 
Then  $\ol{r}\in\mfm_{(\sigma,\bm{\lambda})}^{k}Q$ for all 
$k\in \mN$, and so 
$$
\textstyle \ol{r}\in\bigcap\limits_{k\ge1}\mfm_{(\sigma,\bm{\lambda})}^{k}Q.
$$
 By Krull's intersection theorem (Theorem~\ref{thm:krull}), there exists an
$m\in\mfm_{(\sigma,\bm{\lambda})}$ such that $(1+m)\ol{r}=0$, and so
$c:=1+m\in(M\!:\!r)$. As $(\sigma,\bm{\lambda})\!\in\!\calV(M\!:\!r)$, Lemma~\ref{lem:colon}(1) implies that $c\in \mfm_{(\sigma,\bm{\lambda})}$, 
and in particular, $c(\sigma,\bm{\lambda})=0$.  But  $c(\sigma,\bm{\lambda})\!=\!1+m(\sigma,\bm{\lambda})\!=\!1+0\!=\!1\!\ne\!0$,
  a contradiction. This proves the claim. 

Fix such a $k$. Let $\pi:R^{n}\to(R/\mfm_{(\sigma,\bm{\lambda})}^{k})^{n}$ be as in (V1), i.e., 
given by 
$$
\textstyle 
\pi(\widetilde{r}):=(\widetilde{r}_{1}+\mfm_{(\sigma,\bm{\lambda})}^{k},\cdots,\widetilde{r}_{n}+\mfm_{(\sigma,\bm{\lambda})}^{k})
\text{ for all }\widetilde{r}=(\widetilde{r}_{1},\cdots,\widetilde{r}_{n})\in R^{n}.
$$
As the kernel of $\pi$ is $\mfm_{(\sigma,\bm{\lambda})}^{k}R^{n}$, the above claim gives 
$\pi(r)\notin\pi(M)$. Since $E^{(k)}$ is a
finite-dimensional vector space, by Lemma~\ref{lem:pairing}(2), so is the dual
space of $R/\mfm_{(\sigma,\bm{\lambda})}^{k}$. It follows that 
$R/\mfm_{(\sigma,\bm{\lambda})}^{k}$, and thus also $(R/\mfm_{(\sigma,\bm{\lambda})}^{k})^{n}$ 
are finite-dimensional vector spaces. As $\pi(M)$ is a linear subspace of the
finite-dimensional space $(R/\mfm_{(\sigma,\bm{\lambda})}^{k})^{n}$, and since $\pi(r)\not \in \pi(M)$,  
there exists a linear functional $\ell$ on $(R/\mfm_{(\sigma,\bm{\lambda})}^{k})^{n}$ that vanishes on $\pi(M)$, but not at
$\pi(r)$. (Indeed, choose a basis of $\pi(M)$. As $\pi(r)\notin\pi(M)$, adding $\pi(r)$
gives a linearly independent set, which we extend to a basis of
$(R/\mfm_{(\sigma,\bm{\lambda})}^{k})^{n}$. The linear functional $\ell$ that takes
the value $1$ at $\pi(r)$ and $0$ at all other basis vectors vanishes on
$\pi(M)$, but not at $\pi(r)$.) 

By (V2), this functional $\ell$ is given by a unique
$u\in(E^{(k)})^{n}$, that is, $\ell(\pi(\widetilde{r}))=\langle\widetilde{r},u\rangle$ for all $\widetilde{r}\in R^{n}$. Thus we get 
\begin{gather*}
\langle \widetilde{r},u\rangle=0\text{ for all }\widetilde{r}\in M,
\tag{$\star$}\\
\langle r,u\rangle\ne0 . \tag{$\star\star$}
\end{gather*}
Since $\bm{\lambda}\in(i\mR)^{d}$, we have
$E^{(k)}\subset S$ by Lemma~\ref{lem:exp}, and so $u\in S^{n}$. 
The condition  ($\star$) and Lemma~\ref{lem:dualsolve}(1) imply that 
$\widetilde{r}(\dt,\dbx)u=0$ for all $\widetilde{r}\in M$. Thus 
$u\in\B_{S}(M)$. The equation ($\star\star$) is  $\langle 1\cdot r,u\rangle\ne0$, and so by Lemma~\ref{lem:dualsolve}(2) 
 $r(\dt,\dbx)u\ne0$. Since $u\in\B_{S}(M)$ and $r(\dt,\dbx)u\ne0$, we conclude that 
  $r\notin \M(\B_{S}(M))= \cl_{S}(M)$. 
\end{proof}
\end{spacing}

\vspace{-0.1cm}

\section{The Nullstellensatz}\label{sec:null}

\begin{proof}[Proof of Theorem~\ref{thm:A}] 
Let $M$ be a submodule of $R^{n}$. Suppose that $r\in R^{n}$ satisfies 
$\calV(M\!:\!r)\cap\Lambda=\emptyset$. Let $u\in\B_{S}(M)$, and set
$\widetilde{u}:=r(\dt,\dbx)u\in S$.  If $a\in(M\!:\!r)$, then $ar\in M$, and so
$$
\textstyle
a(\dt,\dbx)\widetilde{u}=a(\dt,\dbx)(r(\dt,\dbx)u)=((ar)(\dt,\dbx))u=0,
$$
because $u\in\B_{S}(M)$ and $ar\in M$. Thus $\widetilde{u}$ is
annihilated by each element of the ideal $\mfi:=(M\!:\!r)$ of $R$. Also, $\calV(\mfi)\cap \Lambda =\calV(M\!:\!r)\cap\Lambda=\emptyset$.
Theorem~\ref{thm:vanish} implies $\widetilde{u}=0$, i.e., $r(\dt,\dbx)u=0$. As $u\in\B_{S}(M)$ was
arbitrary, we conclude that $r\in\M(\B_{S}(M))=\cl_{S}(M)$.

Conversely, if $r\in R^{n}$ is such that $\calV(M\!:\!r)\cap\Lambda\ne\emptyset$, then 
taking any $(\sigma,\bm{\lambda})\in \calV(M\!:\!r)\cap\Lambda$, we get $r\notin\cl_{S}(M)$ by
Theorem~\ref{thm:construct}.
\end{proof}

\begin{proof}[Proof of Corollary~\ref{cor:closedintro}] Suppose that
$\calV(M\!:\!r)\cap\Lambda\ne\emptyset$ for every $r\in R^{n}\setminus M$, i.e., $R^n\setminus M\subset \{r\in R^n\;|\; \calV(M\!:\!r)\cap\Lambda\ne\emptyset\}$. Taking complements in $R^n$, we obtain 
$\{r\in R^n\;|\; \calV(M\!:\!r)\cap\Lambda=\emptyset\}\subset M$. Thus  $\cl_{S}(M)\subset M$ by Theorem~\ref{thm:A}.  Lemma~\ref{lem:galois}(3)  
gives $M\subset \cl_{S}(M)$. So $M= \cl_{S}(M)$, i.e., $M$ is $S$-closed.

Conversely, suppose $M$ is $S$-closed, i.e., $M\!=\! \cl_{S}(M)$. In particular, $\cl_{S}(M)\!\subset\! M$. Theorem~\ref{thm:A} implies $\{r\in R^n\;|\; \calV(M\!:\!r)\cap\Lambda\!=\!\emptyset\}\subset M$. Taking complements in $R^n$, we get $R^n\setminus M\subset \{r\in R^n\;|\; \calV(M\!:\!r)\cap\Lambda\ne\emptyset\}$. Hence $\calV(M\!:\!r)\cap\Lambda\ne\emptyset$ for every
$r\in R^{n}\setminus M$.

For the last assertion, we first note that $\B_{S}(M)$ is a solution set for
each submodule $M$ of $R^{n}$, and that if $U=\B_{S}(\widetilde{M})$ is a solution set,
then 
$$
\textstyle \M(U)=\M(\B_S(\widetilde{M}))=\cl_{S}(\widetilde{M}),
$$
which is $S$-closed by Lemma~\ref{lem:galois}(8). The map
$\B_{S}\circ\M$ is the identity on the collection of solution sets in $S^{n}$,
by Lemma~\ref{lem:galois}(7) with $X=S$. If $M$ is $S$-closed, then
$M=\cl_{S}(M)=\M(\B_{S}(M))$, and so $\M\circ\B_{S}$ is the identity on the
collection of all $S$-closed submodules of $R^{n}$. Finally, both maps reverse
inclusions by Lemma~\ref{lem:galois}(1),(2).
\end{proof}

\begin{remark}\label{rem:compare} Let $M$ be a submodule of $R^n$ and $r \in R^n$.
If $\Lambda$ is replaced by $\mC^{1+d}$, then 
$\calV(M\!:\!r)\cap\Lambda=\emptyset$ becomes $\calV(M\!:\!r)=\emptyset$, which
by Lemma~\ref{lem:colon}(2) means $r\in M$. 
So formally, the analogue of Theorem~\ref{thm:A} with $\mC^{1+d}$ instead of $\Lambda$ says every submodule is $X$-closed, as is the case for
$X=C^{\infty}(\mR^{1+d})$ and $X=\calD'(\mR^{1+d})$ (see \S\ref{sec:introduction}). Likewise, replacing $\Lambda$ by $(i\mR)^{1+d}$ gives a characterisation of
$\calS'(\mR^{1+d})$-closedness which is equivalent to the one in
\cite{Shankar99}. In each case, the set
replacing $\Lambda$ is the set of all $(\sigma,\bm{\lambda})\in\mC^{1+d}$
for which $e_{(\sigma,\bm{\lambda})}$ belongs to the solution space (for $S$,
this is Lemma~\ref{lem:exp}). Thus, for each of the solution spaces
$C^{\infty}(\mR^{1+d})$, $\calD'(\mR^{1+d})$, $\calS'(\mR^{1+d})$, and 
$S=\calL(\calD(\mR_{t}),\calS'(\mR^{d}))$, the Nullstellensatz is formally
determined by the exponentials in the space.\hfill$\Asterisk$
\end{remark}

\section{Primary decomposition form of the Nullstellensatz}\label{sec:primary}

\noindent In this section, we express the Nullstellensatz (Theorem~\ref{thm:A}) using primary decompositions. 
Recall from Theorem~\ref{thm:primdecmod} that every proper submodule $M$ of
$R^{n}$ has an irredundant primary decomposition
$M=Q_{1}\cap\cdots\cap Q_{\nu}$, where $Q_{i}$ is $\mfp_{i}$-primary and the
primes $\mfp_{1},\cdots,\mfp_{\nu}$ are uniquely determined by $M$: they are the
associated primes of $R^{n}/M$. (For $M=R^{n}$, we take $\nu=0$; then $R^{n}/M$
has no associated primes.) 
A prime ideal $\mfp$ of $R$ is called {\em $S$-visible} if
$\calV(\mfp)\cap\Lambda\ne\emptyset$, and {\em $S$-invisible} otherwise.

\begin{theorem}\label{thm:primary}
With the above notation$,$ define 
$$
\textstyle \mfj:=\bigcap\limits_{\mfp_{i} \;S\text{\em-invisible }}\mfp_{i} 
\;\;\text{ \em (and }\mfj:=R\text{ \em if the intersection is empty)}.
$$ 
\noindent  Then 
$$
\textstyle
\begin{array}{ll}
\cl_{S}(M)=\bigcap\limits_{\mfp_{i}\;S\text{\em-visible}} Q_{i}
=\{r\in R^{n}\;|\;\mfj^{k}r\subset M\text{ \em for some }k\in\mN\}
\\
\text{\em (and }\cl_{S}(M)=R^n\text{ \em if the intersection is empty)}
\end{array}
$$
where $\mfj^{k}r:=\{ar\;|\;a\in\mfj^{k}\}$ for $k\in\mN$ and $r\in R^{n}$. 
In
particular$,$ $M$ is $S$-closed if and only if every associated
prime of $R^{n}/M$ is $S$-visible.
\end{theorem}
\begin{proof}
By Theorem~\ref{thm:A}, it is enough to show that for $r\in R^{n}$, the
following are equivalent:
\begin{enumerate}
\item[(a)] $\calV(M\!:\!r)\cap\Lambda=\emptyset$.\phantom{$\bigcap\limits_{\mfp_{i}\; S\text{-visible}}$}
\item[(b)] $ r\in\bigcap\limits_{\mfp_{i}\; S\text{-visible}}Q_{i}$.
\item[(c)] $\mfj^{k}r\subset M$  for some $k\in\mN$.\phantom{$\bigcap$}
\end{enumerate}
For $r\notin Q_{i}$, by Theorem~\ref{thm:primdecmod},  $(Q_{i}\!:\!r)$
is $\mfp_{i}$-primary, and so $\sqrt{(Q_{i}\!:\!r)}=\mfp_{i}$. Also, for $r\in Q_{i}$, we have
$(Q_{i}\!:\!r)=R$. Since $M=Q_{1}\cap\cdots\cap Q_{\nu}$, we have for $a\in R$ that $ar\in M$ if
and only if $ar\in Q_{i}$ for all $i$, and so
$$
\textstyle
(M\!:\!r)=\bigcap\limits_{1\le i\le \nu}(Q_{i}\!:\!r).
$$
As the radical commutes with
finite intersections (see §\ref{sec:notation}),
 $
\textstyle
\sqrt{(M\!:\!r)}\!=\!\bigcap\limits_{i\,:\,r\notin Q_{i}}\mfp_{i}$. So
 \begin{equation}
 \label{1512262127}
\textstyle
\calV(M\!:\!r)=\calV(\sqrt{(M\!:\!r)})=\calV(\bigcap\limits_{i\,:\,r\notin Q_{i}}\mfp_{i})=\bigcup\limits_{i\,:\,r\notin Q_{i}}\calV(\mfp_{i}).
\end{equation}
(Here, an empty intersection is $R$, and an empty union is $\emptyset$. The
index set $\{i\;|\;r\notin Q_{i}\}$ is empty exactly when $r\in M$.)

\smallskip 

\noindent (a)$\Leftrightarrow$(b): By the above, $\calV(M\!:\!r)\cap\Lambda=\emptyset$
if and only if $\mfp_{i}$ is $S$-invisible for every $i$ with $r\notin Q_{i}$,
that is, if and only if $r\in Q_{i}$ for every $S$-visible $\mfp_{i}$.

\smallskip

\noindent (a)$\Leftrightarrow$(c): For each $k\in\mN$, we have
$\mfj^{k}r\subset M$ if and only if $\mfj^{k}\subset(M\!:\!r)$.

We claim that $\mfj^{k}\subset(M\!:\!r)$ for some $k\in\mN$ if and only if
$\mfj\subset\sqrt{(M\!:\!r)}$.
 If $\mfj^{k}\subset(M\!:\!r)$, then
$a^{k}\in(M\!:\!r)$ for all $a\in\mfj$, and so $\mfj\subset\sqrt{(M\!:\!r)}$.
 Conversely, as $R$ is Noetherian, the ideal $(M\!:\!r)$ contains a power of
its radical (see, e.g., \cite[Prop.~7.14]{AM}), and so
$(\sqrt{(M\!:\!r)})^{k}\subset(M\!:\!r)$ for some $k\in\mN$. So if
$\mfj\subset\sqrt{(M\!:\!r)}$, then $\mfj^{k}\subset(M\!:\!r)$. This proves the
claim.

\goodbreak

Next, we claim $\mfj\subset\sqrt{(M\!:\!r)}$ if and only if
$\calV(M\!:\!r)\subset\calV(\mfj)$. If $\mfj\subset\sqrt{(M\!:\!r)}$,
then $\calV(M\!:\!r)=\calV(\sqrt{(M\!:\!r)})\subset\calV(\mfj)$. Conversely, if
$\calV(M\!:\!r)\subset\calV(\mfj)$, then
$\mfj\subset\calI(\calV(\mfj))\subset\calI(\calV(M\!:\!r))=\sqrt{(M\!:\!r)}$, where the last equality follows from  Hilbert's Nullstellensatz
(Theorem~\ref{thm:HNS}). Thus
$$
\textstyle
\text{(c)}
\;\;\Leftrightarrow \;\;[\mfj^{k}\!\subset\!(M\!:\!r)\text{ for some }k\in\mN]
\;\;\Leftrightarrow \;\;\mfj\!\subset\!\sqrt{(M\!:\!r)}
\;\;\Leftrightarrow\;\;\calV(M\!:\!r)\!\subset\!\calV(\mfj).
$$
It  remains to show that (a) holds if and only if
$\calV(M\!:\!r)\subset\calV(\mfj)$.

Suppose (a) holds. Let $i$ be such that $r\notin Q_{i}$. From \eqref{1512262127},
$\calV(\mfp_{i})\subset\calV(M\!:\!r)$, and so
$\calV(\mfp_{i})\cap\Lambda\subset\calV(M\!:\!r)\cap\Lambda=\emptyset$. Thus $\calV(\mfp_{i})\cap\Lambda=\emptyset$, that is,
 $\mfp_{i}$ is $S$-invisible. Hence $\mfj\subset\mfp_{i}$, and so
$\calV(\mfp_{i})\subset\calV(\mfj)$. As this holds for every $i$ with
$r\notin Q_{i}$, we obtain $\calV(M\!:\!r)\subset\calV(\mfj)$.

Conversely, suppose $\calV(M\!:\!r)\subset\calV(\mfj)$. We have
$$
\textstyle
\calV(\mfj)=\bigcup\limits_{\mfp_{i}\; S\text{-invisible}}\calV(\mfp_{i})
$$
(and $\calV(\mfj)=\emptyset$ if $\mfj=R$). Each $\calV(\mfp_{i})$ here
satisfies $\calV(\mfp_{i})\cap\Lambda=\emptyset$. Hence
$\calV(\mfj)\cap\Lambda=\emptyset$, and so
$\calV(M\!:\!r)\cap\Lambda\subset\calV(\mfj)\cap\Lambda=\emptyset$, that is,
(a) holds.
This completes the proof of (a)$\Leftrightarrow$(c).

\smallskip

 Finally, we show that $M$ is $S$-closed if and only if every associated
prime of $R^{n}/M$ is $S$-visible. By the first part, $M$ is
$S$-closed if and only if
$$
\textstyle M=\bigcap\limits_{\mfp_{i}\; S\text{-visible}}Q_{i}.
$$
If every $\mfp_{i}$ is $S$-visible, then the intersection on the right-hand
side runs over all $i\in\{1,\cdots,\nu\}$, and so equals
$Q_{1}\cap\cdots\cap Q_{\nu}=M$, showing that $M$ is $S$-closed.

If some $\mfp_{i}$ is $S$-invisible, then all $j$ with $\mfp_{j}$
$S$-visible satisfy $j\ne i$, and so
\begin{equation}
\label{1512262154}
\textstyle \bigcap\limits_{\mfp_{j}\; S\text{-visible}}Q_{j}\supset\bigcap\limits_{1\le j\le \nu,\;j\ne i}Q_{j}.
\end{equation}
By irredundancy,
 $
\textstyle \bigcap\limits_{1\le j\le \nu,\;j\ne i}Q_{j}\not\subset Q_{i},
$
and so there is an
element
$$
\textstyle
x\in\bigcap\limits_{1\le j\le \nu,\;j\ne i}Q_{j}\text{ such that }x\not\in  Q_{i}.
$$
By the inclusion \eqref{1512262154}, we obtain
$$
\textstyle x\in\bigcap\limits_{\mfp_{j}\; S\text{-visible}}Q_{j}.
$$
On the other hand,
$x\notin M$, as $M\subset Q_{i}$ and we know that $x\notin Q_{i}$. Thus
$$
\textstyle \bigcap\limits_{\mfp_{j}\; S\text{-visible}}Q_{j}\ne M,
$$
and so $M$ is not $S$-closed.
\end{proof}


\begin{thebibliography}{99}

\bibitem{Ago}
A. Agore. 
{\em A First Course in Category Theory}. 
Universitext, Springer, 2023.


\bibitem{AM}
M. Atiyah and I. Macdonald.
{\em Introduction to Commutative Algebra}.
Addison-Wesley, 1969.

\bibitem{BCR} 
J. Bochnak, M. Coste and M.-F. Roy. 
\emph{Real Algebraic Geometry}. 
 Springer, 1998.

\bibitem{CLO}
D. Cox, J. Little, and D. O'Shea.
{\em Ideals, Varieties, and Algorithms. An Introduction to Computational
Algebraic Geometry and Commutative Algebra}. Fifth edition.
Undergraduate Texts in Mathematics, Springer, 2025.

\bibitem{Ehr}
L. Ehrenpreis. 
{\em Fourier Analysis in Several Complex Variables}. 
Pure and Applied Mathematics XVII, Wiley-Interscience, 1970.

\bibitem{Eisenbud} 
D. Eisenbud. 
\emph{Commutative Algebra with a View Toward Algebraic Geometry}. 
Springer,  1995.

\bibitem{Hartshorne}
R. Hartshorne.
\emph{Algebraic Geometry}.
Graduate Texts in Mathematics 52, Springer, 1977.

\bibitem{Hellwig}
G. Hellwig. 
 {\em Partial Differential Equations. An introduction.} Second edition. 
 Mathematische Leitf\"aden, B.G. Teubner, 1977. 


\bibitem{HormanderI} 
L. H\"ormander. 
\emph{The Analysis of Linear Partial Differential Operators I}. 
Second edition. Springer,  1990.

\bibitem{MSS} 
S. Maad Sasane and A. Sasane. 
On the concatenability of solutions of partial differential equations. 
Preprint available at: \href{https://arxiv.org/pdf/2603.08608}{arXiv:2603.08608}.


\bibitem{Mal}
B. Malgrange. 
Syst\`emes diff\'erentiels \`a coefficients constants.
{\em S\'eminaire N. Bourbaki}, 246:79-89, 1964.

\bibitem{Pal}
V. Palamodov. 
{\em Linear Differential Operators with Constant Coefficients}. 
Die Grundlehren der mathematischen Wissenschaften 168, Springer, 1970.

\bibitem{Sasane2003} 
A. Sasane. 
On the Willems closure with respect to $\mathscr{W}_{\mathfrak{s}}$. 
\emph{IMA Journal of Mathematical Control and Information}, 20:217-232, no.2, 2003.

\bibitem{Sasane2004} 
 A. Sasane.
 Time-autonomy and time-controllability of $2$-D behaviours that are tempered in
 the spatial direction. 
 \emph{Multidimensional Systems and Signal Processing}, 15:97-116, no.2, 2004.

\bibitem{SasaneIsrael} 
A. Sasane. 
On the existence of spatially tempered null solutions to linear constant
coefficient PDEs. 
\emph{Israel Journal of Mathematics}, 244:273-291, no.1, 2021.

\bibitem{SasaneWagner} 
A. Sasane and P. Wagner. 
Division problem for spatially periodic distributions. 
\emph{Journal of Mathematical Analysis and Applications}, 
408:70-75, no.1,  2013.

\bibitem{Shankar99} 
S. Shankar. 
The Nullstellensatz for systems of PDE. 
\emph{Advances in Applied Mathematics}, 23:360-374, no.4, 1999. 

\bibitem{Sha}
S. Shankar. 
Geometric completeness of distribution spaces. 
{\em Acta Applicandae Mathematicae}, 77:163-180, no.2, 2003. 

\bibitem{Schwartz}
L. Schwartz. 
{\em Th\'{e}orie des Distributions}. 
Hermann, 1966. 

\bibitem{Treves}
F. Tr\`eves. 
{\em Topological Vector Spaces, Distributions and Kernels}. 
Dover, 2006.

\bibitem{Tyc}
A. Tychonoff. 
Th\'eor\`emes d'unicit\'e pour l'\'equation de la chaleur. 
{\em Matematicheskii Sbornik}, 42:199-216, no.2, 1935. 
Available at: \href{http://mi.mathnet.ru/eng/sm6410}{http://mi.mathnet.ru/eng/sm6410}


\end{thebibliography}
\end{document}